\documentclass{article}
\usepackage{graphicx} 
\usepackage{amssymb,amsmath}
\usepackage{amsthm}
\usepackage{enumitem}
\usepackage{bbm,float,authblk}

\usepackage{tikz}
\usetikzlibrary {decorations.pathmorphing, calc, intersections, backgrounds}

\usepackage[dvipsnames]{xcolor}
\usepackage{hyperref}

\hypersetup{colorlinks=true, citecolor=Magenta, linkcolor=Magenta,urlcolor=Magenta}

\newtheorem{mainthm}{Theorem}

\newtheorem{theorem}{Theorem}[section]
\newtheorem{corollary}[theorem]{Corollary}
\newtheorem{lemma}[theorem]{Lemma}
\newtheorem{proposition}[theorem]{Proposition}

\theoremstyle{definition}

\newtheorem{example}[theorem]{Example}

\def\one{\mathbbm{1}}

\def\Ebb{\mathbb{E}}\def\Rbb{\mathbb{R}}

\def\bottomelt{\hat{0}}

\def\nnegs{\mathbb{R}_{\geq 0}}

\def\topelt{\hat{1}}
\def\wt{\lambda}

\newcommand{\dfn}[1]{\textcolor{cyan!50!black}{\emph{#1}}}

\newcommand{\join}{\vee}
\newcommand{\meet}{\wedge}
\renewcommand{\Join}{\bigvee}
\newcommand{\Meet}{\bigwedge}
\newcommand{\covers}{\gtrdot}
\newcommand{\covered}{\lessdot}

\begin{document}

\title{Correlation inequalities over congruence-uniform lattices}

\author[*]{Nicholas W. Mayers}
\author[*]{Thomas McConville}
\author[**]{Tanvi Thummar}

\affil[*]{Department of Mathematics, Kennesaw State University, Marietta, GA 30060, USA}
\affil[**]{Department of Mathematics, North Carolina State University, Raleigh, NC 27695, USA}

\maketitle

\begin{abstract}
    Fortuin, Kasteleyn, and Ginibre proved that any two increasing functions on a distributive lattice are positively correlated with respect to any log-supermodular weight function.
    We generalize their result to any lattice by restricting to the class of setwise log-supermodular weight functions. 
    For the special case of congruence-uniform lattices, we prove that setwise log-supermodular weight functions admit a nice local characterization.
    To do so, we prove an extension of the Four Functions Theorem by Ahlswede and Daykin that applies to congruence-uniform lattices.
    As another consequence, we obtain a congruence-uniform analogue of Holley's inequality.
\end{abstract}

\section{Introduction}

Given a finite set $L$ with weight function $\wt:L\rightarrow\nnegs$, we consider the quantity
\[ \Ebb_{\wt}(f) := \sum_{x\in L} \wt(x)f(x) \]
for a function $f:L\rightarrow \Rbb$.
Two functions $f,g:L\rightarrow \Rbb$ are said to be \dfn{positively correlated} with respect to $\lambda$ if they satisfy the inequality
\[ \Ebb_{\wt}(f)\cdot \Ebb_{\wt}(g) \leq \Ebb_{\wt}(fg)\cdot \Ebb_{\wt}(1), \]
and they are \dfn{negatively correlated} if the inequality is reversed.
Equivalently, $f$ and $g$ are positively correlated with respect to $\lambda$ if
\begin{equation}\label{eqn:pos_corr}
\sum_{x,y\in L}\wt(x)\wt(y)(f(x)-f(y))(g(x)-g(y)) \geq 0.
\end{equation}

Suppose $L$ is partially ordered.
A function $f$ on $L$ is \dfn{increasing} if $f(x)\leq~f(y)$ whenever $x\leq y$.
Evidently, if $L$ is a totally ordered set and $f,g$ are increasing functions on $L$, then each term in (\ref{eqn:pos_corr}) has the same sign.
Thus, any two increasing functions on a totally ordered set are positively correlated, regardless of the weight function $\lambda$. This result is attributed to Chebyshev; see \cite{graham1983applications}.

In \cite{fortuin1971correlation}, Fortuin, Kasteleyn, and Ginibre extended this result to the case when~$L$ is a distributive lattice by imposing a restriction on the weight function.
They assume $\wt$ is \dfn{log-supermodular}, which means for all $x,y\in L$,
\[ \wt(x)\wt(y) \leq \wt(x\vee y)\wt(x\wedge y). \]
For such a weight function on a distributive lattice, they proved that all increasing functions are positively correlated.
This result is commonly known as the FKG inequality, which generalizes Harris' correlation inequality on Boolean lattices \cite{harris1960lower}.
It has served as a fundamental tool in many areas such as random graphs and percolation theory \cite{appl,percolation1,percolation2}; see also \cite[Chapter 6]{alon2000probmethod}.

The purpose of this paper is to extend the FKG inequality along with other correlation inequalities beyond distributive lattices.
We begin with a result that applies to any finite lattice.
Extend $\wt$ additively so that if $X\subseteq L$, then $\wt(X) := \sum_{x\in X}\wt(x)$ and $\wt(\emptyset)=0$.
In addition, for sets $X,Y\subseteq L$, let 
\[ X\vee Y := \{a\vee b:\ a\in X,\ b\in Y\}\qquad\text{and}\qquad X\wedge Y := \{a\wedge b:\ a\in X,\ b\in Y\}.\] Then saying $\wt$ is \dfn{setwise log-supermodular} when 
\[ \wt(X)\wt(Y)\leq \wt(X\vee Y)\wt (X\wedge Y)\] for all $X,Y\subseteq L$, we have the following.

\begin{mainthm}\label{thm:main}
    Suppose $L$ is a finite lattice.
    If $\wt$ is a setwise log-supermodular weight function on $L$, then all increasing functions on $L$ are positively correlated with respect to $\lambda$.
\end{mainthm}

Our remaining results pertain to the class of congruence-uniform lattices. A finite lattice is \dfn{congruence-uniform} if it can be constructed from a one-element lattice by applying a sequence of interval doublings; see \cite{day1994doubling}. We recall this construction along with equivalent characterizations of congruence-uniformity in Section~\ref{sec:lattice_background}. Every distributive lattice is congruence-uniform. Classic examples of congruence-uniform lattices that are not distributive include the weak order on a finite Coxeter group \cite{Coxetercu} and the Tamari lattice of proper bracketings of a word \cite{tamaricu}.

For our next result we establish the following congruence-uniform analogue of the Four Functions Theorem due to Ahlswede and Daykin \cite{ahlswede78}.

\begin{mainthm}\label{thm:main2}
    Suppose $L$ is a finite congruence-uniform lattice with collection of subsets $S$. Moreover, assume that $\alpha,\beta,\gamma,\delta:S\to\mathbb{R}_{\ge 0}$ are additive functions such that for all $A,B\subseteq L$ satisfying $|A\vee B|=1=|A\wedge B|$, we have \[\alpha(A)\beta(B)\le \gamma(A\vee B)\delta(A\wedge B).\] 
    Then for all $X,Y\subseteq L$, we have
    \[\alpha(X)\beta(Y)\le \gamma(X\vee Y)\delta(X\wedge Y).\]
\end{mainthm}

\noindent
When $L$ is distributive, Theorem~\ref{thm:main2} reduces to the usual Four Functions Theorem. As a corollary of Theorem~\ref{thm:main2}, setting $\alpha=\beta=\gamma=\delta$, one obtains a more efficient means of testing for setwise log-supermodularity when $L$ is congruence-uniform. Specifically, one need only verify log-supermodularity on sets $A,B\subseteq L$ for which $|A\vee B|=|A\wedge B|=1$ (see Corollary~\ref{cor:check}). Having said that, restricting to $\lambda$ positive, this can be further improved. A finite lattice $P$ with minimum element $\bottomelt$ and maximum element $\topelt$ is a \dfn{pseudo-polygon} if its proper part $\overline{P}=P\setminus\{\bottomelt,\topelt\}$ is the direct sum of two lattices $I_1,I_2$; this lattice is a \dfn{polygon} if $I_1$ and $I_2$ are chains.

\begin{mainthm}\label{thm:main3}
    Let $L$ be a finite congruence-uniform lattice. A positive weight function $\wt$ is setwise log-supermodular if and only if for any interval $P=[u,v]$ in $L$ such that $P$ is a pseudo-polygon with decomposition $\overline{P} = I_1\oplus I_2$, we have $\lambda(I_1)\lambda(I_2) \leq \lambda(v)\lambda(u)$.
\end{mainthm}

\noindent
If $L$ is distributive, then every interval pseudo-polygon is a square (see Lemma~\ref{lem:dist_square} and Proposition~\ref{prop:semidist_pseudo_poly}). Utilizing a local characterization of log-supermodularity in distributive lattices established in \cite{bjorner2011q}, it follows that a positive weight function on a distributive lattice is setwise log-supermodular if and only if it is log-supermodular. Thus, Theorems~\ref{thm:main} and~\ref{thm:main3} directly generalize the FKG inequality when the weight function is positive.

Moving to the last of our main results, Holley discovered a condition on pairs of weight functions $\lambda_1,\lambda_2$ on a distributive lattice to ensure that $\Ebb_{\lambda_1}(f)\geq~\Ebb_{\lambda_2}(f)$ for any increasing function $f$ \cite{holley1974remarks}. As an additional consequence of Theorem~\ref{thm:main2}, we obtain the analogous statement for congruence-uniform lattices (see Corollary~\ref{cor:Holley}). Similar to above, restricting to positive weight functions, we are able to obtain a version in terms of covers and pseudo-polygonal intervals. 

\begin{mainthm}\label{thm:main4}
    Let $L$ be a finite congruence-uniform lattice and let $\lambda_1,\lambda_2$ be positive weight functions on $L$ satisfying $\mathbb{E}_{\lambda_1}(1)=\mathbb{E}_{\lambda_2}(1)=1$, i.e. $\lambda_1$ and $\lambda_2$ are probability measures. 
    Assume that 
    \begin{enumerate}
        \item[$(1)$] for every cover $x\lessdot y$ of $L$, we have $\lambda_1(x)\lambda_2(y)\le \lambda_1(y)\lambda_2(x)$; and
        \item[$(2)$] for any interval $P=[u,v]$ in $L$ such that $P$ is a pseudo-polygon with decomposition $\overline{P} = I_1\oplus I_2$, we have $\lambda(I_1)\lambda(I_2) \leq \lambda(v)\lambda(u)$.
    \end{enumerate}
    Then $\Ebb_{\lambda_1}(f)\geq \Ebb_{\lambda_2}(f)$ for any increasing function $f$.
\end{mainthm}

This work was motivated by recent applications of correlation inequalities in combinatorics. A special case of the FKG inequality was used by Liang and Sagan in \cite{liang2026log} to prove remarkable log-concavity or log-convexity results for many integer sequences of combinatorial interest.
The Ahlswede-Daykin Theorem was used in \cite{speyer2026log} to prove inequalities among Littlewood-Richardson coefficients.
Independently, a symmetric function generalization of the Four Functions Theorem applied to intervals of Young's lattice appeared in \cite{chan2026correlation}.

The rest of the paper is organized as follows. In Section~\ref{sec:lattice_background}, we cover the requisite background from the theory of posets. Following this, in Sections~\ref{sec:MCP} and~\ref{sec:FFT} we establish Theorems~\ref{thm:main} and~\ref{thm:main2}, respectively. Then, utilizing Theorem~\ref{thm:main2}, we establish Theorems~\ref{thm:main3} and~\ref{thm:main4} in Section~\ref{sec:CD}.


\section{Lattices background}\label{sec:lattice_background}

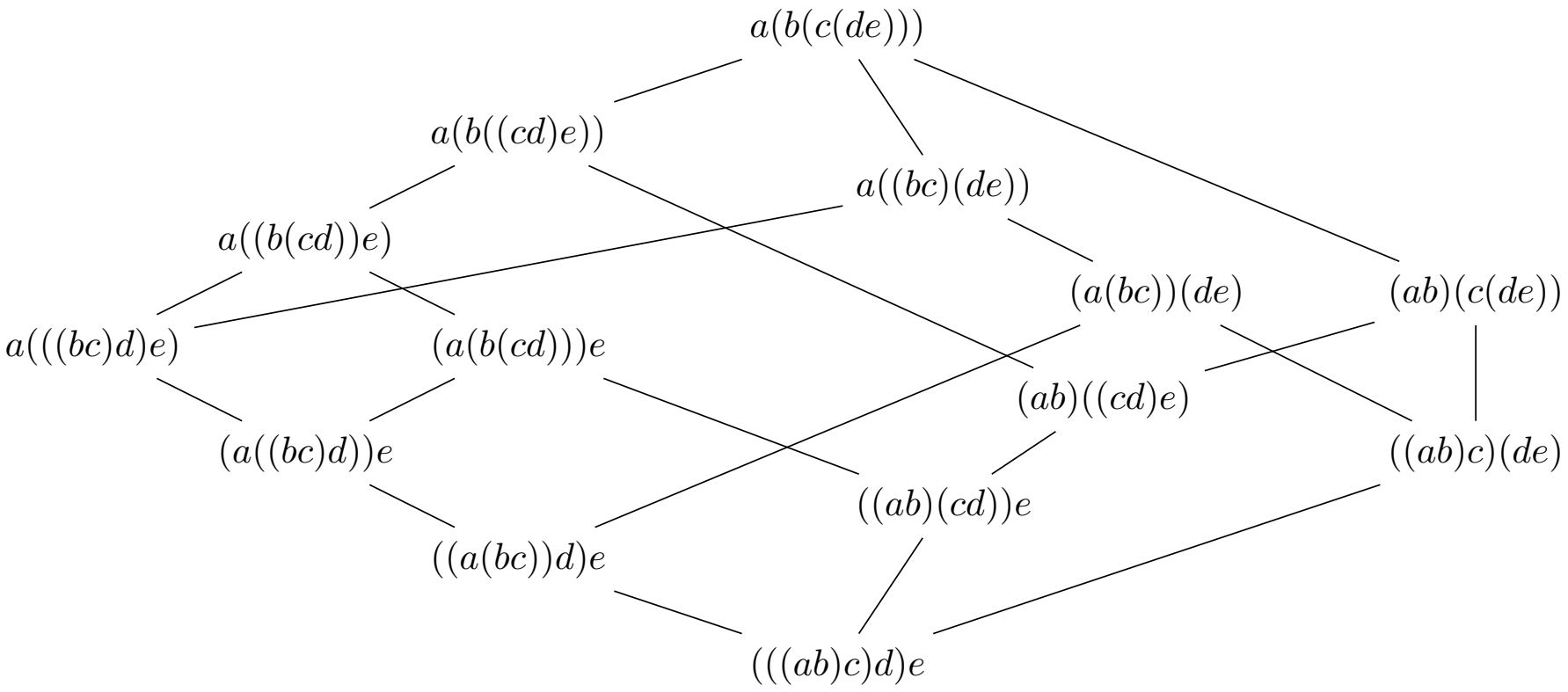
\begin{figure}[h]
    \centering
    $$\scalebox{0.8}{\begin{tikzpicture}
    \node (q0) at (0,0) {$(((ab)c)d)e$};
    \node (q1) at (-3,1) {$((a(bc))d)e$};
    \node (q2) at (-5,2) {$(a((bc)d))e$};
    \node (q3) at (-3,3) {$(a(b(cd)))e$};
    \node (q4) at (-5,4) {$a((b(cd))e)$};
    \node (q5) at (-3,5) {$a(b((cd)e))$};
    \node (q6) at (0,6) {$a(b(c(de)))$};
    \node (q7) at (-7,3) {$a(((bc)d)e)$};
    \node (q8) at (1,1.5) {$((ab)(cd))e$};
    \node (q9) at (6,2) {$((ab)c)(de)$};
    \node (q10) at (2.5,2.5) {$(ab)((cd)e)$};
    \node (q11) at (6,3.5) {$(ab)(c(de))$};
    \node (q12) at (3,3.5) {$(a(bc))(de)$};
    \node (q13) at (1,4.5) {$a((bc)(de))$};

    \draw (q0) -- (q1) -- (q2) -- (q3) -- (q4) -- (q5) -- (q6);
    \draw (q2) -- (q7) -- (q4);
    \draw (q0) -- (q8) -- (q3);
    \draw (q0) -- (q9) -- (q11) -- (q10) -- (q8);
    \draw (q11) -- (q6);
    \draw (q9) -- (q12) -- (q1);
    \draw (q12) -- (q13) -- (q6);
    \draw (q10) -- (q5);
    \draw (q7) -- (q13);
\end{tikzpicture}}$$
    \caption{Tamari lattice on bracketings of a word of length $5$.}
    \label{fig:tamari}
\end{figure}

A \dfn{poset} is a set $P$ together with a relation $\leq$ on $P$ that is reflexive, symmetric, and transitive. For $x,y\in P$, we say $(x,y)$ is a \dfn{cover}, denoted $x\lessdot y$, if $x<y$ and there does not exist $z\in P$ such that $x<z<y$. The \dfn{Hasse diagram} of $P$ is the graph whose vertices are the elements of $P$, where if $p < q$ in $P$ then the vertex $q$ is drawn above $p$ (i.e., with larger $y$ coordinate), and vertices $p$ and $q$ are connected by an edge when $p\lessdot q$ (see, for example, Figure~\ref{fig:tamari}). 

As a running example poset throughout this article, we consider the \dfn{Tamari lattice} of proper bracketings of a word $a_1a_2\ldots a_n$. The covers $x\lessdot y$ correspond to pairs where $y$ is formed from $x$ by replacing a subexpression of the form $((uv)w)$ with $(u(vw))$ where $u,v,w$ are properly bracketed subwords of $a_1a_2\ldots a_n$. The Tamari lattice of the $14$ proper bracketings of $abcde$ is illustrated in Figure~\ref{fig:tamari}.

Two posets $(P,\leq_P)$ and $(Q,\leq_Q)$ are \dfn{isomorphic}, denoted $P\cong Q$, if there exists an order-preserving bijection between their underlying sets whose inverse is also order-preserving. If $(P,\leq_P)$ and $(Q,\leq_Q)$ are disjoint posets, their \dfn{direct sum} $P\oplus Q$ is the poset on the disjoint union $P\sqcup Q$ such that $x\leq y$ if and only if either $x\leq_P y$ or $x\leq_Q y$. Their \dfn{direct product} $P\times Q$ is the ordering on the Cartesian product where $(x_1,y_1) \leq (x_2,y_2)$ if and only if $x_1\leq_P x_2$ and $y_1\leq_Q y_2$.

In this work, a few key subposets of a poset $P$ play an important role. A nonempty subposet of $P$ is a \dfn{chain} if it is totally ordered. An \dfn{ideal} of $P$ is a set $I \subseteq P$ such that if $x\in I$ and $y<x$ for some $y\in P$, then $y\in I$. Dually, a \dfn{filter} of $P$ is a set $I \subseteq P$ such that if $x\in I$ and $x<y$ for some $y\in P$, then~$y\in I$. An \dfn{interval} is a subposet of the form
\[[x,y]:= \{a:\ x\leq a\leq y\} \]
for some $x\leq y$.

A poset is \dfn{bounded} if it has a unique minimum element $\bottomelt$ and unique maximum element $\topelt$.
The \dfn{proper part} of a bounded poset $P$ is the subposet $\overline{P}=P\setminus\{\bottomelt,\topelt\}$. A \dfn{lattice} is a poset such that any two elements have a least upper bound and greatest lower bound. For elements $x,y$ of a lattice, the \dfn{join}~$x\vee y$ is their least upper bound, and the \dfn{meet} $x\wedge y$ is their greatest lower bound. We only consider finite lattices in this paper.
Any finite lattice $L$ is \dfn{complete}, which means meets and joins of arbitrary subsets of $L$ exist.
In particular, $L$ is bounded with $\bottomelt=\bigwedge L$ and $\topelt=\bigvee L$.

We consider several types of lattices, which are defined as follows. A lattice is \dfn{distributive} if for all $x,y,z$, 
\[ (x\wedge y)\vee z = (x\vee z)\wedge(y\vee z)\qquad\text{and}\qquad  (x\vee y)\wedge z = (x\wedge z)\vee (y\wedge z).\]
A lattice is \dfn{semidistributive} if for all $x,y,z$,
\[ x\vee z = y\vee z\ \ \Rightarrow\ \ (x\wedge y)\vee z = x\vee z,\]
and
\[ x\wedge z=y\wedge z\ \ \Rightarrow\ \ (x\vee y)\wedge z = x\wedge z. \]
It is well-known that the two distributive laws are equivalent, whereas the two semidistributive laws are not.

Let $I$ be an interval of a lattice $L$.
The lattice $I\times [2]$ where $[2]=\{1,2\}$ is the direct product of $I$ with a $2$-element chain.
The \dfn{interval doubling} of $L$ at $I$ is the poset
\[ L[I] = (L\setminus I) \sqcup (I\times[2]) \]
such that for $x\in L\setminus I,\ y\in I$ we set $x\leq (y,1)$ if $x\leq y$ and $x\geq (y,2)$ if $x\geq y$. 
It is straight-forward to show that $L[I]$ is a lattice. A finite lattice $L$ is \dfn{congruence-uniform} if either $|L|=1$ or there exists a congruence-uniform lattice $L'$ and interval $I\subseteq L'$ such that $L\cong L'[I]$.

\begin{example}
    The Tamari lattice is a congruence-uniform lattice and polygonal, but not distributive. A sequence of interval doublings starting from the Boolean lattice of rank $3$ and ending with a Tamari lattice is shown in Figure~\ref{fig:cu}.

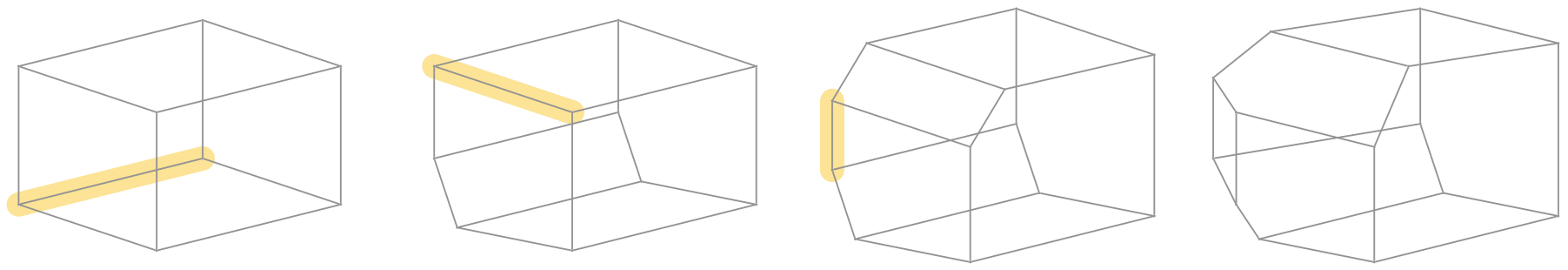
\begin{figure}[h]
    \begin{minipage}{0.24\textwidth}
        \centering
        \scalebox{0.35}{\begin{tikzpicture}

\definecolor{yellow}{rgb}{0.99, 0.89, 0.59} 

\tikzset{element/.style = {circle, draw=gray!85, fill=gray!85, inner sep=0pt}}
\tikzset{edge/.style = {-, line width=1pt, color=gray!85}}
\tikzset{shade/.style = {line width=15pt, color=yellow, line cap=round, line join=round}}

\node[element] (a) at (6,0) {};
\node[element] (b) at (3,1) {};
\node[element] (c) at (10,1) {};
\node[element] (d) at (7,2) {};
\node[element] (e) at (6,3) {};
\node[element] (f) at (3,4) {};
\node[element] (g) at (10,4) {};
\node[element] (h) at (7,5) {};

\draw[edge] (a) -- (b);
\draw[edge] (a) -- (c);
\draw[edge] (a) -- (e);
\draw[edge] (b) -- (d);
\draw[edge] (b) -- (f);
\draw[edge] (c) -- (d);
\draw[edge] (c) -- (g);
\draw[edge] (d) -- (h);
\draw[edge] (e) -- (f);
\draw[edge] (e) -- (g);
\draw[edge] (f) -- (h);
\draw[edge] (g) -- (h);

\begin{scope}[on background layer]
	\draw[shade] (b.center) -- (d.center);
\end{scope}

\end{tikzpicture}}
    \end{minipage} \hfill
    \begin{minipage}{0.24\textwidth}
        \centering
        \scalebox{0.35}{\begin{tikzpicture}

\definecolor{yellow}{rgb}{0.99, 0.89, 0.59} 

\tikzset{element/.style = {circle, draw=gray!85, fill=gray!85, inner sep=0pt}}
\tikzset{edge/.style = {-, line width=1pt, color=gray!85}}
\tikzset{shade/.style = {line width=15pt, color=yellow, line cap=round, line join=round}}

\node[element] (a) at (6,0) {};
\node[element] (c) at (10,1) {};
\node[element] (e) at (6,3) {};
\node[element] (f) at (3,4) {};
\node[element] (g) at (10,4) {};
\node[element] (h) at (7,5) {};

\node[element] (b) at (3.5,0.5) {};
\node[element] (d) at (7.5,1.5) {};
\node[element] (bb) at (3,2) {};
\node[element] (dd) at (7,3) {};

\draw[edge] (a) -- (b);
\draw[edge] (a) -- (c);
\draw[edge] (a) -- (e);
\draw[edge] (b) -- (d);
\draw[edge] (c) -- (d);
\draw[edge] (c) -- (g);
\draw[edge] (e) -- (f);
\draw[edge] (e) -- (g);
\draw[edge] (f) -- (h);
\draw[edge] (g) -- (h);

\draw[edge] (b) -- (bb);
\draw[edge] (d) -- (dd);
\draw[edge] (bb) -- (dd);
\draw[edge] (bb) -- (f);
\draw[edge] (dd) -- (h);

\begin{scope}[on background layer]
	\draw[shade] (e.center) -- (f.center);
\end{scope}

\end{tikzpicture}}
    \end{minipage}
    \begin{minipage}{0.24\textwidth}
        \centering
        \scalebox{0.35}{\begin{tikzpicture}

\definecolor{yellow}{rgb}{0.99, 0.89, 0.59} 

\tikzset{element/.style = {circle, draw=gray!85, fill=gray!85, inner sep=0pt}}
\tikzset{edge/.style = {-, line width=1pt, color=gray!85}}
\tikzset{shade/.style = {line width=15pt, color=yellow, line cap=round, line join=round}}

\node[element] (a) at (6,0) {};
\node[element] (c) at (10,1) {};
\node[element] (g) at (10,4.5) {};
\node[element] (h) at (7,5.5) {};

\node[element] (b) at (3.5,0.5) {};
\node[element] (d) at (7.5,1.5) {};
\node[element] (bb) at (3,2) {};
\node[element] (dd) at (7,3) {};

\node[element] (e) at (6,2.5) {};
\node[element] (f) at (3,3.5) {};
\node[element] (ee) at (6.75,3.75) {};
\node[element] (ff) at (3.75,4.75) {};

\draw[edge] (a) -- (b);
\draw[edge] (a) -- (c);
\draw[edge] (a) -- (e);
\draw[edge] (b) -- (d);
\draw[edge] (c) -- (d);
\draw[edge] (c) -- (g);
\draw[edge] (e) -- (f);
\draw[edge] (g) -- (h);

\draw[edge] (b) -- (bb);
\draw[edge] (d) -- (dd);
\draw[edge] (bb) -- (dd);
\draw[edge] (bb) -- (f);
\draw[edge] (dd) -- (h);

\draw[edge] (e) -- (ee);
\draw[edge] (f) -- (ff);
\draw[edge] (ee) -- (ff);
\draw[edge] (ee) -- (g);
\draw[edge] (ff) -- (h);

\begin{scope}[on background layer]
	\draw[shade] (bb.center) -- (f.center);
\end{scope}

\end{tikzpicture}}
    \end{minipage}
    \begin{minipage}{0.24\textwidth}
        \centering
        \scalebox{0.35}{\begin{tikzpicture}

\definecolor{yellow}{rgb}{0.99, 0.89, 0.59} 

\tikzset{element/.style = {circle, draw=gray!85, fill=gray!85, inner sep=0pt}}
\tikzset{edge/.style = {-, line width=1pt, color=gray!85}}
\tikzset{shade/.style = {line width=15pt, color=yellow, line cap=round, line join=round}}

\node[element] (a) at (6,0) {};
\node[element] (c) at (10,1) {};
\node[element] (g) at (10,4.75) {};
\node[element] (h) at (7,5.5) {};

\node[element] (b) at (3.5,0.5) {};
\node[element] (d) at (7.5,1.5) {};
\node[element] (dd) at (7,3) {};

\node[element] (e) at (6,2.5) {};
\node[element] (ee) at (6.75,4.25) {};
\node[element] (ff) at (3.75,5) {};

\node[element] (bb) at (3,1.25) {};
\node[element] (f) at (3,3.25) {};
\node[element] (bbbb) at (2.5,2.25) {};
\node[element] (ffff) at (2.5,4) {};

\draw[edge] (a) -- (b);
\draw[edge] (a) -- (c);
\draw[edge] (a) -- (e);
\draw[edge] (b) -- (d);
\draw[edge] (c) -- (d);
\draw[edge] (c) -- (g);
\draw[edge] (e) -- (f);
\draw[edge] (g) -- (h);

\draw[edge] (b) -- (bb);
\draw[edge] (d) -- (dd);
\draw[edge] (bb) -- (f);
\draw[edge] (dd) -- (h);

\draw[edge] (e) -- (ee);
\draw[edge] (ee) -- (ff);
\draw[edge] (ee) -- (g);
\draw[edge] (ff) -- (h);

\draw[edge] (bb) -- (bbbb);
\draw[edge] (f) -- (ffff);
\draw[edge] (bbbb) -- (ffff);
\draw[edge] (ffff) -- (ff);
\draw[edge] (bbbb) -- (dd);

\end{tikzpicture}}
    \end{minipage}
    \caption{A sequence of interval doublings}
    \label{fig:cu}
\end{figure}
    
\end{example}

Recall from the introduction that a lattice $P$ is a \dfn{pseudo-polygon} if its proper part $\overline{P}$ is the direct sum of two lattices $I_1,I_2$, while it is a \dfn{polygon} if $I_1$ and $I_2$ are chains. A polygon with exactly four elements is called a \dfn{square}. A \dfn{sublattice} of $L$ is a subposet whose meet and join operations are the restrictions of the corresponding operations on $L$. We refer to a sublattice that is isomorphic to a polygon as a \dfn{sublattice polygon}. If the interval $[x,y]$ is a polygon, we call it an \dfn{interval polygon}. Since $[x,y]$ is a sublattice of $L$, every interval polygon is a sublattice polygon. A lattice is \dfn{polygonal} if 
\begin{itemize}
    \item whenever $x\lessdot a$ and $x\lessdot b$, the interval $[x,a\vee b]$ is a polygon, and
    \item whenever $c\lessdot y$ and $d\lessdot y$, the interval $[c\wedge d,y]$ is a polygon.
\end{itemize}
Similarly, a lattice is \dfn{pseudo-polygonal} if 
\begin{itemize}
    \item whenever $x \covered a$ and $x \covered b$, the interval $[x, a \join b]$ is a pseudo-polygon, and
    \item whenever $c \covered y$ and $d \covered y$, the interval $[c \meet d, y]$ is a pseudo-polygon.
\end{itemize}
Equivalently, a lattice is pseudo-polygonal if the following conditions are satisfied:
\begin{itemize}
    \item Whenever $x \covered a$ and $x \covered b$,
    \begin{itemize}
        \item there exists a unique $p \covered a \join b$ such that $p \geq a$,
        \item there exists a unique $q \covered a \join b$ such that $q \geq b$, and
        \item if $x \covered z \leq a \join b$, then $z = a$ or $z = b$.
    \end{itemize}
    \item Whenever $c \covered y$ and $d \covered y$,
    \begin{itemize}
        \item there exists a unique $p \covers c \meet d$ such that $p \leq c$,
        \item there exists a unique $q \covers c \meet d$ such that $q \leq d$, and
        \item if $c\meet d\leq z \covered y$, then $z = c$ or $z = d$.
    \end{itemize}
\end{itemize}
We refer to a sublattice that is isomorphic to a pseudo-polygon as a \dfn{sublattice pseudo-polygon}. If the interval $[x,y]$ is a pseudo-polygon, we call it an \dfn{interval pseudo-polygon}.

\begin{lemma}\label{lem:dist_square}
    If $L$ is a distributive lattice, then every sublattice pseudo-polygon of $L$ is a square.
\end{lemma}

\begin{proof}
    Let $P$ be a sublattice pseudo-polygon of a distributive lattice $L$.
    Let~$I_1,I_2$ be sublattices of $P$ such that $\overline{P}=I_1\oplus I_2$.
    If $x,y\in I_1,\ z\in I_2$ such that $x\leq y$, then
    \[ x = x\vee\bottomelt = x\vee (y\wedge z) = (x\vee y)\wedge (x\vee z) = y\wedge \topelt = y. \]
    Since all elements of $I_1$ are comparable to $\min(I_1)$, we deduce that $|I_1|=1$. By a similar argument, we have $|I_2|=1$.
\end{proof}

As the semidistributive laws are a weakening of the distributive laws, it is clear that any distributive lattice is semidistributive.
The connection between semidistributivity and polygonality is less clear from the definitions.
Nevertheless, they have the following relation.

\begin{proposition}\label{prop:semidist_pseudo_poly}
    Every finite semidistributive lattice is pseudo-polygonal.
\end{proposition}

\begin{proof}
Let $L$ be a finite semidistributive lattice.
Suppose $x \covered a$ and $x \covered b$ such that $a \neq b$, and denote $a \join b = y$.
Then by the definition of join, there exists $p \covered y \in [x, y]$ such that $p \geq a$ and $p \ngeq b$.
Assume there also exists $p' \neq p$ such that $p' \covered y$, $p' \geq a$, and $p' \ngeq b$.
We see that $p \meet b = x$ and $p' \meet b = x$. However, $(p \join p') \meet b = y \meet b = b$,
contradicting meet-semidistributivity of~$L$. Thus, $p$ must be unique.
Similarly, there exists a unique $q \covered y$ such that $q \geq b$ and $q \ngeq a$.

Now suppose there exists $x \covered z \leq y$ such that $z \neq a \neq b$.
Observe that $z \meet a = z \meet b = x$. However, $z \meet (a \join b) = z \meet y = z$, contradicting meet-semidistributivity of~$L$. Hence, $z = a$ or $z = b$.

Using a dual argument and join-semidistributivity of $L$, we can verify the second condition to conclude that $L$ is pseudo-polygonal.
\end{proof}

Finally, for the sake of the proof of Theorem~\ref{thm:main2}, we require the notion of a ``lattice congruence". A \dfn{lattice congruence} $\Theta$ on a lattice $L$ is an equivalence relation such that if $x\cong y~\mathrm{mod}~\Theta$, then $x\wedge z\cong y\wedge z~\mathrm{mod}~\Theta$ and $x\vee z\cong y\vee z~\mathrm{mod}~\Theta$ for all $x,y,z\in L$. If $\Theta$ is a lattice congruence of $L$, the set of equivalence classes $L/\Theta$ inherits a lattice structure from $L$: $[x]\wedge [y]=[x\wedge y]$ and $[x]\vee [y]=[x\vee y]$ for all $x,y\in L$. The lattice $L/\Theta$ is called a \dfn{lattice quotient} of $L$, and the natural map $L\to L/\Theta$ is a \dfn{lattice quotient map}. The following characterization of lattice congruences corresponds to Proposition 9-5.2 of \cite{reading2016book}.

\begin{proposition}\label{prop:nathan}
    An equivalence relation $\Theta$ on a finite lattice $L$ is a lattice congruence if and only if the following three conditions hold:
    \begin{enumerate}
        \item[$(i)$] Each equivalence class forms an interval of $L$.
        \item[$(ii)$] The map $\pi_{\downarrow}$ mapping each element to the bottom element of its equivalence class is order-preserving.
        \item[$(iii)$] The map $\pi^{\uparrow}$ mapping each element to the top element of its equivalence class is order-preserving.
    \end{enumerate}
\end{proposition}


\section{Proof of Theorem~\ref{thm:main}}\label{sec:MCP}

The main goal of this section is to prove Theorem~\ref{thm:main}. Given a lattice $L$ and a weight function $\lambda:L\to\mathbb{R}_{\ge 0}$, we begin with some equivalent formulations for when all increasing functions on $L$ are positively correlated with respect to $\lambda$. 
Given real-valued functions $f,g$ on a poset $P$ and a weight function $\lambda:P\to\mathbb{R}_{\ge 0}$, we define the quantity
\[ \Omega_\lambda(f,g) = \sum_{x,y\in P} \wt(x) \wt(y)(f(x)-f(y))(g(x)- g(y)). \]
We observe that $\Omega_\lambda$ is a symmetric bilinear form on the space of functions on~$P$.

\begin{lemma}\label{lem:omega}
    Functions $f,g$ on a poset $P$ are positively correlated with respect to the weight function $\lambda$ if and only if $\Omega_\lambda(f,g)\geq 0$.
\end{lemma}

\begin{proof}
    By direct calculation, we have
    \begin{align*}
        \Omega_\lambda(f,g) &= \sum_{y\in P} \wt(y)\sum_{x\in P} \wt(x)f(x)g(x) + \sum_{x\in P}\wt(x)\sum_{y\in P}\wt(y)f(y)g(y)\\
        &\hspace{1cm} - \sum_{x\in P}\wt(x)f(x)\sum_{y\in P}\wt(y)g(y) - \sum_{y\in P}\wt(y)f(y)\sum_{x\in P}\wt(x)g(x)\\
        &= 2\Ebb_{\wt}(fg)\Ebb_{\wt}(1) - 2\Ebb_{\wt}(f)\Ebb_{\wt}(g).
    \end{align*}
    Since $f,g$ are positively correlated with respect to $\lambda$ if and only if $\Ebb_{\wt}(f)\Ebb_{\wt}(g)\leq \Ebb_{\wt}(fg)\Ebb_{\wt}(1)$, the result follows.
\end{proof}

Recall that a function $f$ on $P$ is increasing if $f(x)\leq f(y)$ for all $x\leq y$.
Dually, $f$ is decreasing if $f(x)\geq f(y)$ for all $x\leq y$. Notice that in both cases we allow equality.
A function $f$ on $P$ is \dfn{monotone} if it is either increasing or decreasing.

Two functions on $P$ are \dfn{comonotone} if both are increasing or both are decreasing.
They are \dfn{countermonotone} if one is increasing and the other is decreasing.

\begin{lemma}\label{lem:MCP_monotone}
    For a weight function $\wt$ on a poset $P$, the following statements are equivalent.
    \begin{enumerate}
        \item[$(i)$] All increasing functions on $P$ are positively correlated with respect to $\lambda$.
        \item[$(ii)$] Any two comonotone functions are positively correlated with respect to $\lambda$.
        \item[$(iii)$] Any two countermonotone functions are negatively correlated with respect to $\lambda$.
    \end{enumerate}
\end{lemma}

\begin{proof}
    The key observation is that a function $f$ on $P$ is increasing if and only if $-f$ is decreasing.
    Combined with Lemma~\ref{lem:omega}, the identities
    \[ \Omega_\lambda(-f,g) = -\Omega_\lambda(f,g) = \Omega_\lambda(f,-g) \]
    give the desired equivalence.
\end{proof}

For a subset $A$ of a poset $P$, the indicator function $\one_A:P\to \Rbb$ is the function defined by
\[ \one_A(x) = \begin{cases} 1\ &\mbox{if }x\in A\\0\ &\mbox{if }x\notin A\end{cases}. \]
If $A$ is an order filter of $L$, then $\one_A(x)$ is an increasing function.

\begin{lemma}\label{lem:mcp_filter}
    Suppose $P$ is a poset with weight function $\wt$. 
    Then all increasing functions on $P$ are positively correlated with respect to $\lambda$ if and only if the indicator functions $\one_A,\one_B$ are positively correlated with respect to $\lambda$ for any two filters $A,B$.
\end{lemma}

\begin{proof}
    By induction, one can show that, up to a constant, any increasing function on $P$ is a nonnegative linear combination of indicator functions of filters.
    Thus, the result again follows from Lemma~\ref{lem:omega} and the bilinearity of $\Omega_\lambda$.
\end{proof}

\begin{proof}[Proof of Theorem~\ref{thm:main}]

    Let $L$ be a lattice with setwise log-supermodular weight function $\wt$.
    By Lemma~\ref{lem:mcp_filter}, it is enough to show that any two indicator functions of filters are positively correlated with respect to $\lambda$.

    Let $I,J$ be filters of $L$.
    Since $\wt$ is setwise log-supermodular,
    \[ \wt(I)\wt(J)\leq \wt(I\vee J)\wt(I\wedge J). \] By definition $\Ebb_{\wt}(\one_I)=\wt(I)$ and $\Ebb_{\wt}(\one_J)=\wt(J)$. Since $I$ and $J$ are upward closed, any element of $I\vee J$ is in the intersection $I\cap J$.
    On the other hand, if~$x\in I\cap J$, then the identity $x\vee x=x$ shows that $x\in I\vee J$.
    Hence, we have equality $I\vee J=I\cap J$.
    Thus, 
    \[ E_{\wt}(\one_I\one_J) = \wt(I\cap J) = \wt(I\vee J). \] Putting this together, we have
    \begin{align*}
        E_{\wt}(\one_I)E_{\wt}(\one_J) &= \wt(I)\wt(J)\\
        &\leq \wt(I\vee J)\wt(I\wedge J)\\
        &\leq \wt(I\cap J)\wt(L)\\
        &= E_{\wt}(\one_I\one_J)E_{\wt}(1),
    \end{align*}
    as desired.
\end{proof}

\begin{example}\label{ex:pentagon}
    Consider the pentagon lattice on $L=\{x_1,x_2,x_3,x_4,x_5\}$ in Figure~\ref{fig:pentagon1} with the weight function $\lambda$ indicated on the right side. We remark that~$L$ is isomorphic to the Tamari lattice on bracketings of a word of length~$4$. The indicator functions of the order filters $I=\{x_2,x_3,x_5\}$ and $J=\{x_4,x_5\}$ satisfy: 
    \begin{align*}
        \mathbb{E}_{\lambda}(\mathbbm{1}_I) &= 2+1+2 = 5\\
        \mathbb{E}_{\lambda}(\mathbbm{1}_J) &= 4+2 = 6\\
        \mathbb{E}_{\lambda}(\mathbbm{1}_I\mathbbm{1}_J) &= 2\\
        \mathbb{E}_{\lambda}(1) &= 6+2+1+4+2 = 15.
    \end{align*}
    We see that 
    \[ \mathbb{E}_{\lambda}(\mathbbm{1}_I\mathbbm{1}_J)\mathbb{E}_{\lambda}(1) - \mathbb{E}_{\lambda}(\mathbbm{1}_I)\mathbb{E}_{\lambda}(\mathbbm{1}_J) = 2\cdot 15 - 5\cdot 6 = 0. \]
    By Lemma~\ref{lem:omega}, this is equivalent to $\Omega_\lambda(\mathbbm{1}_I,\mathbbm{1}_J)=0$.

    Indeed, any two increasing functions on $L$ are positively correlated. This can be detected by applying Theorem~\ref{thm:main} if we can show that $\lambda$ is setwise log-supermodular, i.e., verifying the inequality 
    \[ \lambda(X)\lambda(Y)\leq \lambda(X\vee Y)\lambda(X\wedge Y) \] 
    for all subsets $X,Y\subseteq L$. We will revisit this example after Theorem~\ref{thm:main3}. For now, let's consider the case $X=I,\ Y=J$ from before. Then $X\vee Y = \{x_5\}$ and $X\wedge Y = L$, so this inequality is exactly the same as above.

    \begin{figure}[h]
        \centering
        $$\begin{tikzpicture}
\begin{scope}
    \node[draw,circle] (n1) at (0,0) {$x_1$};
    \node[draw,circle] (n2) at (-2,1) {$x_2$};
    \node[draw,circle] (n3) at (-2,2.5) {$x_3$};
    \node[draw,circle] (n4) at (0,3.5) {$x_5$};
    \node[draw,circle] (n5) at (2,1.75) {$x_4$};
    \draw (n1) -- (n2) -- (n3) -- (n4) -- (n5) -- (n1);    
\end{scope}
\begin{scope}[xshift=6cm]
    \node[draw,circle] (n1) at (0,0) {$6$};
    \node[draw,circle] (n2) at (-2,1) {$2$};
    \node[draw,circle] (n3) at (-2,2.5) {$1$};
    \node[draw,circle] (n4) at (0,3.5) {$2$};
    \node[draw,circle] (n5) at (2,1.75) {$4$};
    \draw (n1) -- (n2) -- (n3) -- (n4) -- (n5) -- (n1);    
\end{scope}
\end{tikzpicture}$$
        \caption{Pentagon lattice (left) with a weight function (right)}
        \label{fig:pentagon1}
    \end{figure}
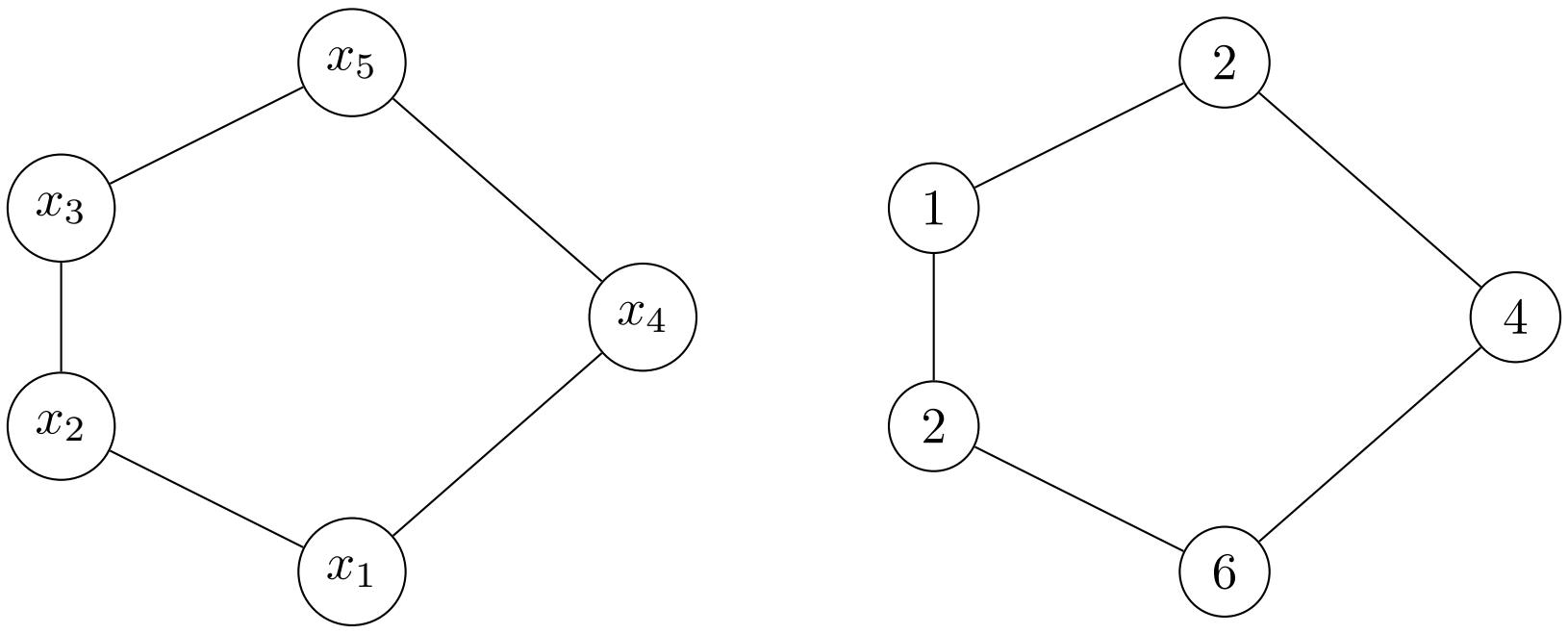
\end{example}


\section{Proof of the Four Functions Theorem}\label{sec:FFT}

We begin this section with an example application of Theorem~\ref{thm:main2}.

\begin{example}
    We continue with the pentagon lattice example. We use the four functions $\alpha,\beta,\gamma,\delta$ indicated in Figure~\ref{fig:fourfunction}. For example, the bottom element $x_1$ having label $(0,1,0,1)$ indicates that $\alpha(x_1)=0,\ \beta(x_1)=1,\ \gamma(x_1)=0$, and $\delta(x_1)=1$. If $A,B\subseteq L$ are such that $|A\vee B|=1=|A\wedge B|$, then we claim that there are two possibilities: either $|A|=1=|B|$, or one of the two sets is $\{x_2,x_3\}$ and the other is $\{x_4\}$. In any of these cases, one can check that $\alpha(A)\beta(B)$ is either $0$ or $1$, and when $\alpha(A)\beta(B)=1$, we have $\gamma(A\vee B)\delta(A\wedge B)=1$ as well. Hence, Theorem~\ref{thm:main2} implies
    \[\alpha(X)\beta(Y) \leq \gamma(X\vee Y)\delta(X\wedge Y) \]
    for any subsets $X,Y\subseteq L$.

    \begin{figure}[h]
        \centering
        $$\begin{tikzpicture}
\begin{scope}
    \node (n1) at (0,0) {$(0,1,0,1)$};
    \node (n2) at (-2,1) {$(1,0,1,1)$};
    \node (n3) at (-2,2.5) {$(0,1,1,1)$};
    \node (n4) at (0,3.5) {$(1,0,1,0)$};
    \node (n5) at (2,1.75) {$(1,1,1,1)$};
    \draw (n1) -- (n2) -- (n3) -- (n4) -- (n5) -- (n1);    
\end{scope}
\end{tikzpicture}$$
        \caption{Pentagon lattice labeled by a four-tuple of functions $(\alpha,\beta,\gamma,\delta)$}
        \label{fig:fourfunction}
    \end{figure}
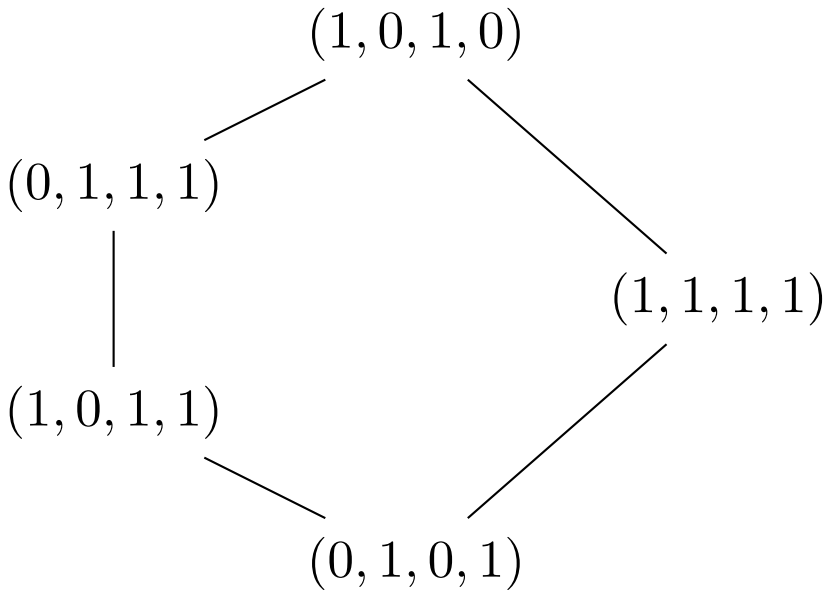
\end{example}

Before proving the full version of the Four Functions Theorem for congruence-uniform lattices, we isolate the case where $|L|=2$.
Since the only $2$-element lattice is distributive, the original Four Functions Theorem of Ahlswede and Daykin \cite{ahlswede78} already applies to give the following result.

\begin{lemma}\label{lem:AD2}
    Let $L=[2]$ be a two-element chain. 
    If $\alpha,\beta,\gamma,\delta$ are four functions on $L$ such that
    \begin{align*}
        \alpha(1)\beta(1) &\leq \gamma(1)\delta(1),\\
        \alpha(1)\beta(2) &\leq \gamma(2)\delta(1),\\
        \alpha(2)\beta(1) &\leq \gamma(2)\delta(1),\\
        \alpha(2)\beta(2) &\leq \gamma(2)\delta(2),
    \end{align*}
    then for all $A,B\subseteq L$,
    \[ \alpha(A)\beta(B) \leq \gamma(A\vee B)\delta(A\wedge B). \]
\end{lemma}

\begin{proof}[Proof of Theorem~\ref{thm:main2}]
    We proceed by induction on $|L|$. 
    Let $\alpha,\beta,\gamma,\delta:L\to\Rbb_{\geq 0}$, and extend these functions additively to subsets of $L$.
    For subsets $A,B$ satisfying $|A\vee B|=1$ and $|A\wedge B|=1$, we assume $\alpha(A)\beta(B) \leq \gamma(A\vee B)\delta(A\wedge B)$. For the base case, if $|L|=1$, then the result is immediate from our assumption on the four functions.

    Now assume $|L|>1$ with the result holding for all smaller congruence-uniform lattices. Let $A,B$ be any two subsets of $L$.
    We wish to prove
    \begin{equation}\label{eqn:fft_main}
        \alpha(A)\beta(B) \leq \gamma(A\vee B)\delta(A\wedge B).
    \end{equation}
    Observe that if $A$ or $B$ is empty, then 
    \[ \alpha(A)\beta(B)=0 = \gamma(A\vee B)\delta(A\wedge B). \]
    Hence, we may assume $A$ and $B$ are both nonempty. 

    Since $L$ is a congruence-uniform lattice with $|L|>1$, there exists a congruence-uniform lattice $L'$ and an interval $I\subseteq L'$ such that $L\cong L'[I]$. It is straightforward to verify that pairing elements of $L$ associated with $(i,1)$ and $(i,2)$ in~$L'[I]$ for $i\in I$ defines a lattice congruence $\Theta$ on $L$. By construction, $L / \Theta \cong L'$, and each $\Theta$-equivalence class has either one or two elements. 
    Moreover, the collection of equivalence classes of size $2$ correspond to the interval $I$ of $L'$.

    We define four functions $\alpha',\beta',\gamma',\delta'$ on $L'$ where 
    \[ \alpha'([x]) = \sum_{\substack{y\in[x]\\y\in A}}\alpha(y), \hspace{2cm} \beta'([x]) = \sum_{\substack{y\in[x]\\y\in B}} \beta(y), \]
    \[ \gamma'([x]) = \sum_{\substack{y\in[x]\\y\in A\vee B}}\gamma(y), \hspace{2cm} \delta'([x]) = \sum_{\substack{y\in[x]\\y\in A\wedge B}} \delta(y).\]
    Observe that $\alpha'(L')=\alpha(A)$ and $\beta'(L')=\beta(B)$. Moreover, since $L' = L'\vee L' = L'\wedge L'$, we have that $\gamma'(L')=\gamma(A\vee B)$ and $\ \delta'(L')=\delta(A\wedge B)$. 
    Hence, Inequality~(\ref{eqn:fft_main}) is equivalent to the statement $\alpha'(L')\beta'(L')\leq \gamma'(L')\delta'(L')$. For subsets $C,D\subseteq L'$ where $|C\vee D|=1 = |C\wedge D|$, we prove
    \begin{equation}\label{eqn:fft}
        \alpha'(C)\beta'(D) \leq \gamma'(C\vee D)\delta'(C\wedge D). 
    \end{equation}
    The desired result then follows by induction since $L'$ is a smaller congruence-uniform lattice than $L$.

    Suppose $C\vee D = \{[v]\}$ and $C\wedge D=\{ [u] \}$.
    Define sets \[\widetilde{C} = \{x\in A:\ [x]\in C\}\qquad\text{and}\qquad \widetilde{D} = \{x\in B:\ [x]\in D\}.\]
    By definition, we have $\alpha'(C) = \alpha(\widetilde{C})$ and $\beta'(D) = \beta(\widetilde{D})$.
    Since $\Theta$ is a lattice congruence on $L$, it follows that $\widetilde{C}\vee \widetilde{D}\subseteq [v]$ and $\widetilde{C}\wedge \widetilde{D}\subseteq [u]$. If either $[v]\cap (A\vee B)$ or $[u]\cap (A\wedge B)$ is empty, then either $\widetilde{C}$ or $\widetilde{D}$ is empty.
    As before, this case gives
    \[ \alpha'(C)\beta'(D) = 0 = \gamma'([v])\delta'([u]). \]

    \begin{figure}[h]
        \centering
        \scalebox{0.57}{\begin{tikzpicture}

\definecolor{orange}{rgb}{0.91, 0.44, 0.16}
\definecolor{yellow}{rgb}{0.99, 0.89, 0.59} 
\definecolor{green}{rgb}{0.58, 0.76, 0.15} 
\definecolor{blue}{rgb}{0, 0.35, 0.59} 
\definecolor{purple}{rgb}{0.59, 0.44, 0.74} 
\definecolor{maroon}{rgb}{0.75, 0, 0}
\definecolor{cyan}{rgb}{0.42, 0.82, 0.84}

\tikzset{element/.style = {circle, draw, fill=black, inner sep=2pt}}
\tikzset{edge/.style = {-, line width=1pt, color=gray!70}}
\tikzset{shade/.style = {line width=15pt, color=yellow, line cap=round, line join=round}}

\node[element] (a) at (7,0) {};
\node[element] (b) at (6,1) {};
\node[element] (c) at (8,1) {};
\node[element] (d) at (5,2) {};
\node[element] (e) at (6,3) {};
\node[element] (f) at (9,2) {};
\node[element] (g) at (3,4) {};
\node[element] (h) at (5,4) {};
\node[element] (i) at (8,3) {};
\node[element] (j) at (10,3) {};
\node[element] (l) at (4,5) {};
\node[element] (k) at (2,5) {};
\node[element] (m) at (9,4) {};
\node[element] (n) at (11,4) {};
\node[element] (p) at (10,5) {};
\node[element] (o) at (3,6) {};
\node[element] (q) at (7,8) {};
\node[element] (r) at (6,9){};

\draw[edge] (a) -- (b);
\draw[edge] (a) -- (c);
\draw[edge] (b) -- (d);
\draw[edge] (c) -- (e);
\draw[edge] (c) -- (f);
\draw[edge] (d) -- (e);
\draw[edge] (d) -- (g);
\draw[edge] (e) -- (h);
\draw[edge] (f) -- (i);
\draw[edge] (f) -- (j);
\draw[edge] (i) -- (m);
\draw[edge] (j) -- (n);
\draw[edge] (m) -- (p);
\draw[edge] (n) -- (p);
\draw[edge] (p) -- (q);
\draw[edge] (g) -- (k);
\draw[edge] (g) -- (l);
\draw[edge] (h) -- (l);
\draw[edge] (l) -- (o);
\draw[edge] (l) -- (q);
\draw[edge] (k) -- (o);
\draw[edge] (o) -- (r);
\draw[edge] (q) -- (r);

\begin{scope}[on background layer]
	\draw[shade] (b.center) -- (d.center);
\end{scope}

\draw[very thick, orange] (3.2,5.8) arc[radius=3mm, start angle=315, end angle=495] -- (1.8,5.2) arc[radius=3mm, start angle=135, end angle=315] -- cycle;
\draw[font=\Large] (2.5,6.5) node[orange] {$A$};

\draw[very thick, maroon] (10.25,5.1) arc[radius=3mm, start angle=30, end angle=150] -- (7.9,3.25) arc[radius=3mm, start angle=120, end angle=230] -- (8.75,1.9) arc[radius=3mm, start angle=210, end angle=330] -- (11.1,3.7) arc[radius=3mm, start angle=300, end angle=420] -- cycle;
\draw[font=\Large] (11,5) node[maroon] {$B$};

\draw[very thick, blue] (k) circle(4mm);
\draw[font=\Large] (1.5,4.2) node[blue] {$C = \tilde{C}$};

\draw[very thick, green] (10,2.6) arc[radius=4mm, start angle=270, end angle=450] -- (8,3.4) arc[radius=4mm, start angle=90, end angle=270] -- cycle;
\draw[font=\Large] (9,3) node[green] {$D = \tilde{D}$};

\end{tikzpicture}}
        \caption{$[u]$ and $[v]$ are singletons}
        \label{case1}
    \end{figure}
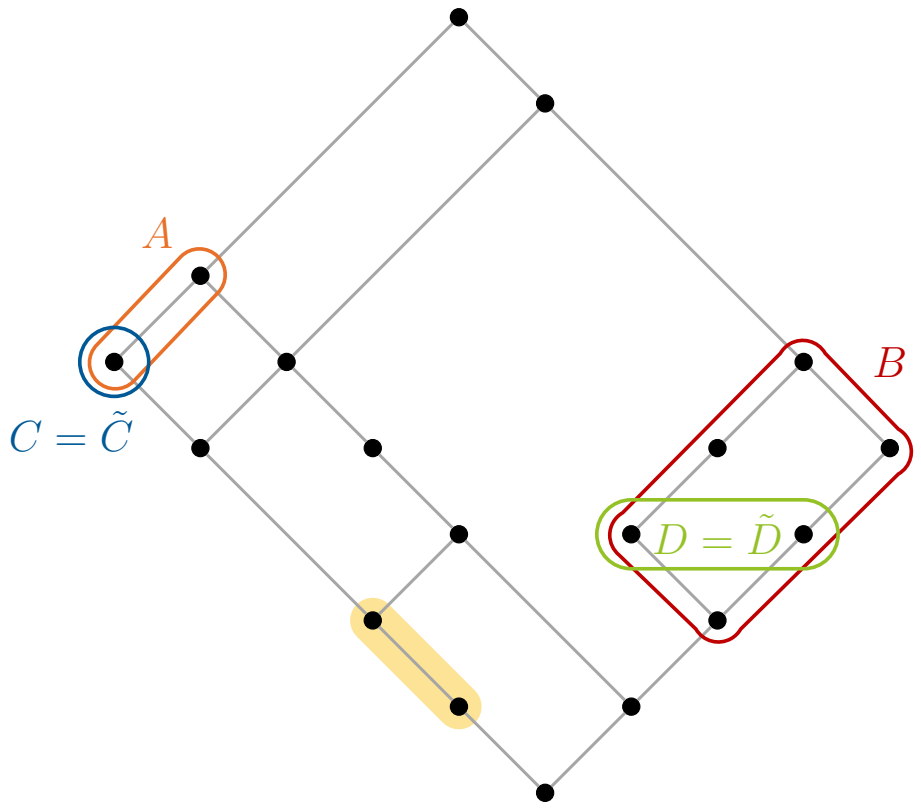 

    \noindent
    Thus, moving forward, we assume that $\widetilde{C}$ and $\widetilde{D}$ are nonempty so that 
    \begin{equation}\label{eq4:FF}
        \emptyset\neq \widetilde{C}\wedge\widetilde{D}\subseteq [u]\qquad\text{and}\qquad \emptyset\neq \widetilde{C}\vee\widetilde{D}\subseteq [v].
    \end{equation} To complete the proof, we distinguish several cases based on the cardinalities of~$[u]$ and $[v]$.
    \bigskip

    \noindent
    \textbf{Case 1:} $[u]$ and $[v]$ are both singletons. In this case,
    \[ \alpha'(C)\beta'(D) = \alpha(\widetilde{C})\beta(\widetilde{D})\leq \gamma(v)\delta(u), \]
    where the latter inequality holds by hypothesis on the four functions $\alpha,\beta,\gamma,\delta$.
    Since we may assume $\widetilde{C}$ and $\widetilde{D}$ are nonempty, from conditions $(\ref{eq4:FF})$ we deduce $\gamma(v)\delta(u) = \gamma'([v])\delta'([u])$, establishing Inequality~(\ref{eqn:fft}).
    This case is illustrated in Figure~\ref{case1}.
    The yellow shaded edge represents the lattice congruence $\Theta$.
    In other words, that edge represents the interval doubling.
    \bigskip

    \noindent
    \textbf{Case 2:} $[u]$ is a singleton and $[v]$ is not. Let $[v]=\{v_1,v_2\}$ where $v_1<v_2$.
    If $[x]\in C$ and $[y]\in D$ are both in $I$, then $[x]\wedge[y] = [x\wedge y]$ is also in $I$, contradicting the hypothesis on $[u]$.
    Hence, at most one of the two sets $C,D$ contains an element of $I$.
    Without loss of generality, we assume $D\cap I=\emptyset$.
    We split $\widetilde{C}$ into two sets $\widetilde{C}_1,\widetilde{C}_2$ where
    \[ \widetilde{C}_2 = \{ x\in \widetilde{C}:\ [x]\in I,\ x=\pi^{\uparrow}(x) \}, \]
    and $\widetilde{C}_1 = \widetilde{C}\setminus\widetilde{C}_2$ with $\pi^\uparrow$ as in Proposition~\ref{prop:nathan}.
    Then for all $x_1\in\widetilde{C}_1,\ x_2\in\widetilde{C}_2,$ and $y\in\widetilde{D}$, considering the definition of $L'[I]\cong L$, we have $x_1\vee y = v_1$ and $x_2\vee y=v_2$. 
    Therefore, if $\widetilde{C}_1,\widetilde{C}_2,\widetilde{D}$ are all nonempty, we have
    \begin{align*}
        \alpha'(C)\beta'(D) &= \alpha(\widetilde{C})\beta(\widetilde{D})\\
        &= \alpha(\widetilde{C}_1)\beta(\widetilde{D}) + \alpha(\widetilde{C}_2)\beta(\widetilde{D})\\
        &\leq \gamma(\widetilde{C}_1\vee \widetilde{D})\delta(\widetilde{C}_1\wedge \widetilde{D}) + \gamma(\widetilde{C}_2\vee \widetilde{D})\delta(\widetilde{C}_2\wedge \widetilde{D})\\
        &=\gamma(v_1)\delta(u) + \gamma(v_2)\delta(u) \\
        &=(\gamma(v_1)+ \gamma(v_2))\delta(u)\\
        &= \gamma'([v])\delta'([u]).        
    \end{align*}
    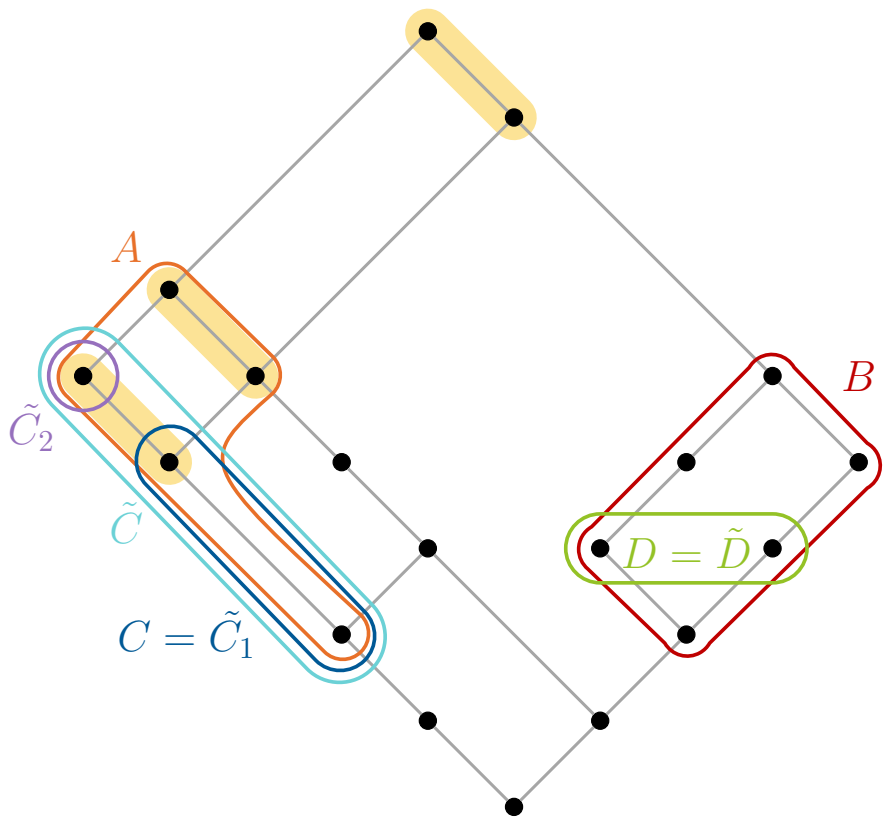
\begin{figure}[h]
        \centering
        \scalebox{0.57}{\begin{tikzpicture}

\definecolor{orange}{rgb}{0.91, 0.44, 0.16}
\definecolor{yellow}{rgb}{0.99, 0.89, 0.59} 
\definecolor{green}{rgb}{0.58, 0.76, 0.15} 
\definecolor{blue}{rgb}{0, 0.35, 0.59} 
\definecolor{purple}{rgb}{0.59, 0.44, 0.74} 
\definecolor{maroon}{rgb}{0.75, 0, 0}
\definecolor{cyan}{rgb}{0.42, 0.82, 0.84}

\tikzset{element/.style = {circle, draw, fill=black, inner sep=2pt}}
\tikzset{edge/.style = {-, line width=1pt, color=gray!70}}
\tikzset{shade/.style = {line width=15pt, color=yellow, line cap=round, line join=round}}

\node[element] (a) at (7,0) {};
\node[element] (b) at (6,1) {};
\node[element] (c) at (8,1) {};
\node[element] (d) at (5,2) {};
\node[element] (e) at (6,3) {};
\node[element] (f) at (9,2) {};
\node[element] (g) at (3,4) {};
\node[element] (h) at (5,4) {};
\node[element] (i) at (8,3) {};
\node[element] (j) at (10,3) {};
\node[element] (l) at (4,5) {};
\node[element] (k) at (2,5) {};
\node[element] (m) at (9,4) {};
\node[element] (n) at (11,4) {};
\node[element] (p) at (10,5) {};
\node[element] (o) at (3,6) {};
\node[element] (q) at (7,8) {};
\node[element] (r) at (6,9){};

\draw[edge] (a) -- (b);
\draw[edge] (a) -- (c);
\draw[edge] (b) -- (d);
\draw[edge] (c) -- (e);
\draw[edge] (c) -- (f);
\draw[edge] (d) -- (e);
\draw[edge] (d) -- (g);
\draw[edge] (e) -- (h);
\draw[edge] (f) -- (i);
\draw[edge] (f) -- (j);
\draw[edge] (i) -- (m);
\draw[edge] (j) -- (n);
\draw[edge] (m) -- (p);
\draw[edge] (n) -- (p);
\draw[edge] (p) -- (q);
\draw[edge] (g) -- (k);
\draw[edge] (g) -- (l);
\draw[edge] (h) -- (l);
\draw[edge] (l) -- (o);
\draw[edge] (l) -- (q);
\draw[edge] (k) -- (o);
\draw[edge] (o) -- (r);
\draw[edge] (q) -- (r);

\begin{scope}[on background layer]
	\draw[shade] (g.center) -- (k.center);
	\draw[shade] (l.center) -- (o.center);
	\draw[shade] (q.center) -- (r.center);
\end{scope}

\draw[very thick, orange] (3.2,6.2) arc[radius=3mm, start angle=40, end angle=135] -- (1.8,5.2) arc[radius=3mm, start angle=135, end angle=230] -- (4.8,1.8) arc[radius=3mm, start angle=225, end angle=405] .. controls (3.3,4) .. (4.2,4.8) arc[radius=3mm, start angle=315, end angle=405] -- cycle;
\draw[font=\Large] (2.5,6.5) node[orange] {$A$};

\draw[very thick, maroon] (10.25,5.1) arc[radius=3mm, start angle=30, end angle=150] -- (7.9,3.25) arc[radius=3mm, start angle=120, end angle=230] -- (8.75,1.9) arc[radius=3mm, start angle=210, end angle=330] -- (11.1,3.7) arc[radius=3mm, start angle=300, end angle=420] -- cycle;
\draw[font=\Large] (11,5) node[maroon] {$B$};

\draw[very thick, blue] (4.7,1.7) arc[radius=4mm, start angle=225, end angle=405] -- (3.3,4.3) arc[radius=4mm, start angle=45, end angle=225] -- cycle;
\draw[font=\Large] (3.2,2) node[blue] {$C = \tilde{C_1}$};

\draw[very thick, cyan] (2.4,5.4) arc[radius=5.3mm, start angle=45, end angle=225] -- (4.6,1.6) arc[radius=5.3mm, start angle=225, end angle=405] -- cycle;
\draw[font=\Large] (2.5,3.3) node[cyan] {$\tilde{C}$};

\draw[very thick, purple] (k) circle(4mm);
\draw[font=\Large] (1.4,4.4) node[purple] {$\tilde{C_2}$};

\draw[very thick, green] (10,2.6) arc[radius=4mm, start angle=270, end angle=450] -- (8,3.4) arc[radius=4mm, start angle=90, end angle=270] -- cycle;
\draw[font=\Large] (9,3) node[green] {$D = \tilde{D}$};

\end{tikzpicture}}
        \caption{$[u]$ is a singleton and $[v]$ is not a singleton, $\tilde{C_1}$ and $\tilde{C_2}$ are non-empty}
        \label{case2}
    \end{figure}

    \noindent
    In the case that either $\widetilde{C}_1$ or $\widetilde{C}_2$ is empty, we get the desired inequality by a similar argument to the case where $[u]$ and $[v]$ are singletons.
    If $\widetilde{D}$ is empty, then $\beta'(D)=0$, which is enough to establish Inequality~(\ref{eqn:fft}).
    These cases are illustrated in Figures~\ref{case2}~and~\ref{case3}.
    Again, the yellow shaded edges are contracted by the lattice congruence $\Theta$, so those edges represent the interval doubling.
    The case where $[v]$ is a singleton and $[u]$ is not is handled dually.
    \begin{figure}[h]
        \begin{minipage}{0.49\textwidth}
            \centering
            \scalebox{0.57}{\begin{tikzpicture}

\definecolor{orange}{rgb}{0.91, 0.44, 0.16}
\definecolor{yellow}{rgb}{0.99, 0.89, 0.59} 
\definecolor{green}{rgb}{0.58, 0.76, 0.15} 
\definecolor{blue}{rgb}{0, 0.35, 0.59} 
\definecolor{purple}{rgb}{0.59, 0.44, 0.74} 
\definecolor{maroon}{rgb}{0.75, 0, 0}
\definecolor{cyan}{rgb}{0.42, 0.82, 0.84}

\tikzset{element/.style = {circle, draw, fill=black, inner sep=2pt}}
\tikzset{edge/.style = {-, line width=1pt, color=gray!70}}
\tikzset{shade/.style = {line width=15pt, color=yellow, line cap=round, line join=round}}

\node[element] (a) at (7,0) {};
\node[element] (b) at (6,1) {};
\node[element] (c) at (8,1) {};
\node[element] (d) at (5,2) {};
\node[element] (e) at (6,3) {};
\node[element] (f) at (9,2) {};
\node[element] (g) at (3,4) {};
\node[element] (h) at (5,4) {};
\node[element] (i) at (8,3) {};
\node[element] (j) at (10,3) {};
\node[element] (l) at (4,5) {};
\node[element] (k) at (2,5) {};
\node[element] (m) at (9,4) {};
\node[element] (n) at (11,4) {};
\node[element] (p) at (10,5) {};
\node[element] (o) at (3,6) {};
\node[element] (q) at (7,8) {};
\node[element] (r) at (6,9){};

\draw[edge] (a) -- (b);
\draw[edge] (a) -- (c);
\draw[edge] (b) -- (d);
\draw[edge] (c) -- (e);
\draw[edge] (c) -- (f);
\draw[edge] (d) -- (e);
\draw[edge] (d) -- (g);
\draw[edge] (e) -- (h);
\draw[edge] (f) -- (i);
\draw[edge] (f) -- (j);
\draw[edge] (i) -- (m);
\draw[edge] (j) -- (n);
\draw[edge] (m) -- (p);
\draw[edge] (n) -- (p);
\draw[edge] (p) -- (q);
\draw[edge] (g) -- (k);
\draw[edge] (g) -- (l);
\draw[edge] (h) -- (l);
\draw[edge] (l) -- (o);
\draw[edge] (l) -- (q);
\draw[edge] (k) -- (o);
\draw[edge] (o) -- (r);
\draw[edge] (q) -- (r);

\begin{scope}[on background layer]
	\draw[shade] (g.center) -- (k.center);
	\draw[shade] (l.center) -- (o.center);
	\draw[shade] (q.center) -- (r.center);
\end{scope}

\draw[very thick, orange] (3.2,6.2) arc[radius=3mm, start angle=45, end angle=225] .. controls (3.7,5) .. (2.8,4.2) arc[radius=3mm, start angle=135, end angle=315] -- (4.2,4.8) arc[radius=3mm, start angle=315, end angle=405] -- cycle;
\draw[font=\Large] (2.5,6.5) node[orange] {$A$};

\draw[very thick, maroon] (10.25,5.1) arc[radius=3mm, start angle=30, end angle=150] -- (7.9,3.25) arc[radius=3mm, start angle=120, end angle=230] -- (8.75,1.9) arc[radius=3mm, start angle=210, end angle=330] -- (11.1,3.7) arc[radius=3mm, start angle=300, end angle=420] -- cycle;
\draw[font=\Large] (11,5) node[maroon] {$B$};

\draw[very thick, blue] (4.7,1.7) arc[radius=4mm, start angle=225, end angle=405] -- (3.3,4.3) arc[radius=4mm, start angle=45, end angle=225] -- cycle;
\draw[font=\Large] (3.9,2) node[blue] {$C$};

\draw[very thick, cyan] (g) circle(5mm);
\draw[font=\Large] (1.8,3.5) node[cyan] {$\tilde{C} = \tilde{C_1}$};

\draw[very thick, green] (10,2.6) arc[radius=4mm, start angle=270, end angle=450] -- (8,3.4) arc[radius=4mm, start angle=90, end angle=270] -- cycle;
\draw[font=\Large] (9,3) node[green] {$D = \tilde{D}$};

\end{tikzpicture}}
        \end{minipage} \hfill
        \begin{minipage}{0.49\textwidth}
            \centering
            \scalebox{0.57}{\begin{tikzpicture}

\definecolor{orange}{rgb}{0.91, 0.44, 0.16}
\definecolor{yellow}{rgb}{0.99, 0.89, 0.59} 
\definecolor{green}{rgb}{0.58, 0.76, 0.15} 
\definecolor{blue}{rgb}{0, 0.35, 0.59} 
\definecolor{purple}{rgb}{0.59, 0.44, 0.74} 
\definecolor{maroon}{rgb}{0.75, 0, 0}
\definecolor{cyan}{rgb}{0.42, 0.82, 0.84}

\tikzset{element/.style = {circle, draw, fill=black, inner sep=2pt}}
\tikzset{edge/.style = {-, line width=1pt, color=gray!70}}
\tikzset{shade/.style = {line width=15pt, color=yellow, line cap=round, line join=round}}

\node[element] (a) at (7,0) {};
\node[element] (b) at (6,1) {};
\node[element] (c) at (8,1) {};
\node[element] (d) at (5,2) {};
\node[element] (e) at (6,3) {};
\node[element] (f) at (9,2) {};
\node[element] (g) at (3,4) {};
\node[element] (h) at (5,4) {};
\node[element] (i) at (8,3) {};
\node[element] (j) at (10,3) {};
\node[element] (l) at (4,5) {};
\node[element] (k) at (2,5) {};
\node[element] (m) at (9,4) {};
\node[element] (n) at (11,4) {};
\node[element] (p) at (10,5) {};
\node[element] (o) at (3,6) {};
\node[element] (q) at (7,8) {};
\node[element] (r) at (6,9){};

\draw[edge] (a) -- (b);
\draw[edge] (a) -- (c);
\draw[edge] (b) -- (d);
\draw[edge] (c) -- (e);
\draw[edge] (c) -- (f);
\draw[edge] (d) -- (e);
\draw[edge] (d) -- (g);
\draw[edge] (e) -- (h);
\draw[edge] (f) -- (i);
\draw[edge] (f) -- (j);
\draw[edge] (i) -- (m);
\draw[edge] (j) -- (n);
\draw[edge] (m) -- (p);
\draw[edge] (n) -- (p);
\draw[edge] (p) -- (q);
\draw[edge] (g) -- (k);
\draw[edge] (g) -- (l);
\draw[edge] (h) -- (l);
\draw[edge] (l) -- (o);
\draw[edge] (l) -- (q);
\draw[edge] (k) -- (o);
\draw[edge] (o) -- (r);
\draw[edge] (q) -- (r);

\begin{scope}[on background layer]
	\draw[shade] (g.center) -- (k.center);
	\draw[shade] (l.center) -- (o.center);
	\draw[shade] (q.center) -- (r.center);
\end{scope}

\draw[very thick, orange] (3.2,5.8) arc[radius=3mm, start angle=315, end angle=495] -- (1.8,5.2) arc[radius=3mm, start angle=135, end angle=315] -- cycle;
\draw[font=\Large] (2.5,6.5) node[orange] {$A$};

\draw[very thick, maroon] (10.25,5.1) arc[radius=3mm, start angle=30, end angle=150] -- (7.9,3.25) arc[radius=3mm, start angle=120, end angle=230] -- (8.75,1.9) arc[radius=3mm, start angle=210, end angle=330] -- (11.1,3.7) arc[radius=3mm, start angle=300, end angle=420] -- cycle;
\draw[font=\Large] (11,5) node[maroon] {$B$};

\draw[very thick, blue] (4.8,1.8) arc[radius=3mm, start angle=225, end angle=405] -- (3.2,4.2) arc[radius=3mm, start angle=45, end angle=225] -- cycle;
\draw[font=\Large] (3.9,2) node[blue] {$C$};

\draw[very thick, cyan] (k) circle(4mm);
\draw[font=\Large] (1.2,4.3) node[cyan] {$\tilde{C} = \tilde{C_2}$};

\draw[very thick, green] (10,2.6) arc[radius=4mm, start angle=270, end angle=450] -- (8,3.4) arc[radius=4mm, start angle=90, end angle=270] -- cycle;
\draw[font=\Large] (9,3) node[green] {$D = \tilde{D}$};

\end{tikzpicture}}
        \end{minipage}
        \caption{$[u]$ is a singleton and $[v]$ is not a singleton, $\tilde{C_2}$ or $\tilde{C_1}$ is empty}
        \label{case3}
    \end{figure}
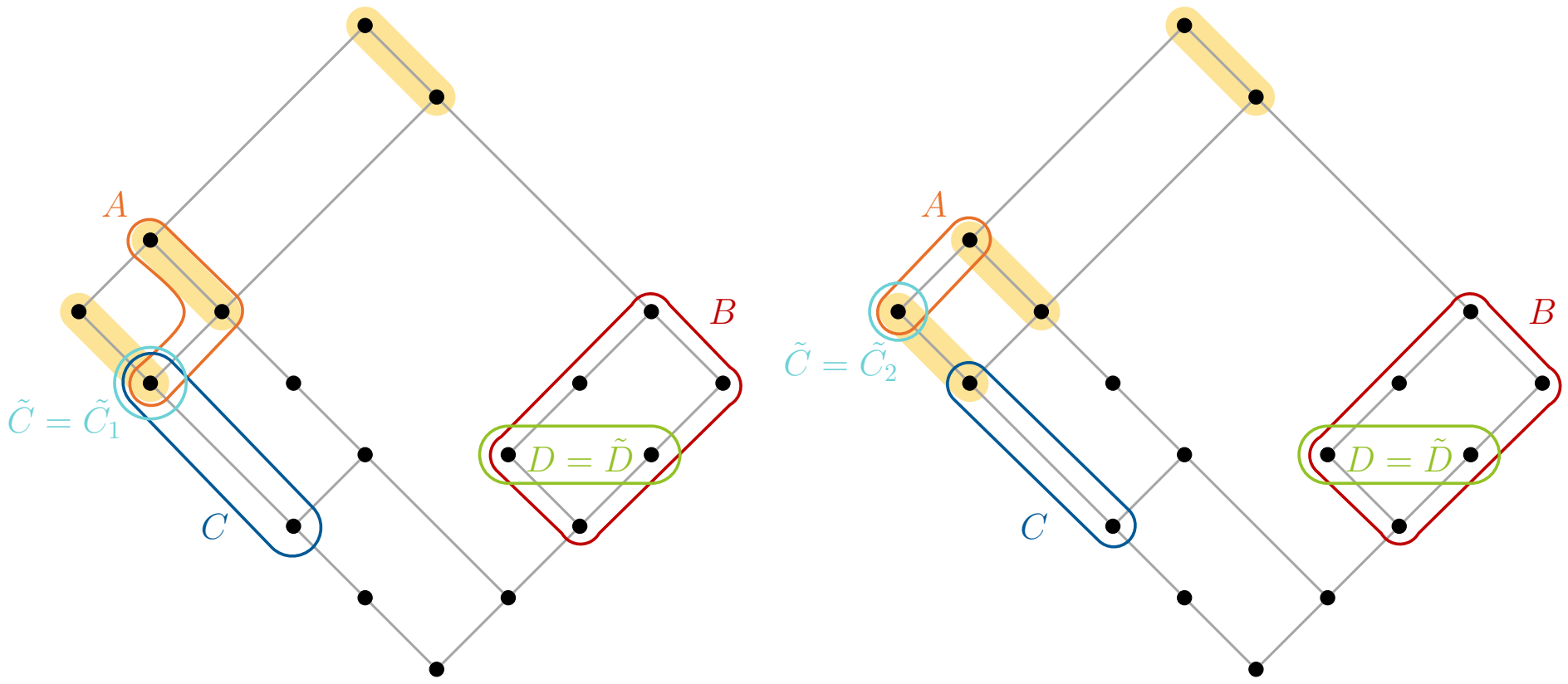
    \bigskip

    \noindent
    \textbf{Case 3:} $[u]$ and $[v]$ are both in $I$.
    Set $[u]=\{u_1,u_2\}$ and $[v]=\{v_1,v_2\}$ where $u_1<u_2$ and $v_1<v_2$.
    Since $I$ is an interval, the sets $C$ and $D$ are subsets of~$I$.
    Partition $\widetilde{C}$ into sets $\widetilde{C}_1,\widetilde{C}_2$ as in the previous case, and likewise partition $\widetilde{D}$ into $\widetilde{D}_1,\widetilde{D}_2$.
    We observe that $\widetilde{C}_i\vee \widetilde{D}_j = \{v_{\max\{i,j\}}\}$ and $\widetilde{C}_i\wedge \widetilde{D}_j = \{u_{\min\{i,j\}}\}$.
    This case is illustrated in Figure~\ref{case4}.
    Once again, the yellow shaded edges are contracted by the lattice congruence $\Theta$, so those edges represent the interval doubling.
    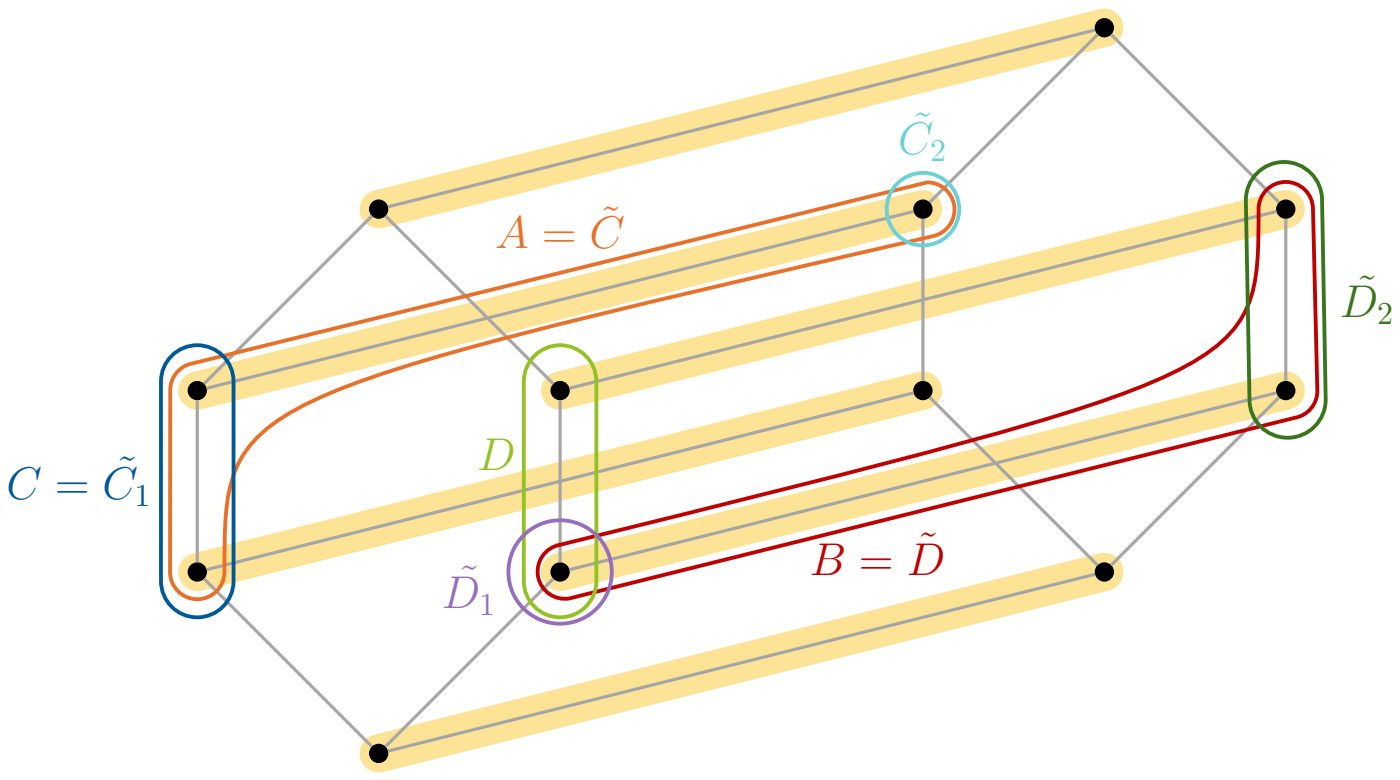
\begin{figure}[h]
        \centering
        \scalebox{0.6}{\begin{tikzpicture}

\definecolor{orange}{rgb}{0.91, 0.44, 0.16}
\definecolor{yellow}{rgb}{0.99, 0.89, 0.59} 
\definecolor{green}{rgb}{0.58, 0.76, 0.15} 
\definecolor{blue}{rgb}{0, 0.35, 0.59} 
\definecolor{purple}{rgb}{0.59, 0.44, 0.74} 
\definecolor{maroon}{rgb}{0.75, 0, 0}
\definecolor{cyan}{rgb}{0.42, 0.82, 0.84}
\definecolor{pink}{rgb}{0.79, 0, 0.46}
\definecolor{dark_green}{rgb}{0.22, 0.46, 0.11}

\tikzset{element/.style = {circle, draw, fill=black, inner sep=2pt}}
\tikzset{edge/.style = {-, line width=1pt, color=gray!70}}
\tikzset{shade/.style = {line width=12pt, color=yellow, line cap=round, line join=round}}

\node[element] (a) at (7,0) {};
\node[element] (b) at (5,2) {};
\node[element] (c) at (9,2) {};
\node[element] (d) at (5,4) {};
\node[element] (e) at (9,4) {};
\node[element] (f) at (7,6) {};
\node[element] (aa) at (15,2) {};
\node[element] (bb) at (13,4) {};
\node[element] (cc) at (17,4) {};
\node[element] (dd) at (13,6) {};
\node[element] (ee) at (17,6) {};
\node[element] (ff) at (15,8) {};

\draw[edge] (a) -- (b);
\draw[edge] (a) -- (c);
\draw[edge] (b) -- (d);
\draw[edge] (c) -- (e);
\draw[edge] (d) -- (f);
\draw[edge] (e) -- (f);
\draw[edge] (a) -- (aa);
\draw[edge] (b) -- (bb);
\draw[edge] (c) -- (cc);
\draw[edge] (d) -- (dd);
\draw[edge] (e) -- (ee);
\draw[edge] (f) -- (ff);
\draw[edge] (aa) -- (bb);
\draw[edge] (aa) -- (cc);
\draw[edge] (bb) -- (dd);
\draw[edge] (cc) -- (ee);
\draw[edge] (dd) -- (ff);
\draw[edge] (ee) -- (ff);

\begin{scope}[on background layer]
	\draw[shade] (a.center) -- (aa.center);
	\draw[shade] (b.center) -- (bb.center);
	\draw[shade] (c.center) -- (cc.center);
	\draw[shade] (d.center) -- (dd.center);
	\draw[shade] (e.center) -- (ee.center);
	\draw[shade] (f.center) -- (ff.center);
\end{scope}

\draw[very thick, orange] (4.7,2) arc[radius=3mm, start angle=180, end angle=360] .. controls (5.3,3.9) .. (13.1,5.7) arc[radius=3mm, start angle=280, end angle=450] -- (4.95,4.3) arc[radius=3mm, start angle=100, end angle=180] -- cycle;
\draw[font=\Large] (9,5.8) node[orange] {$A = \tilde{C}$};

\draw[very thick, maroon] (17.3,6) arc[radius=3mm, start angle=0, end angle=180] .. controls (16.7,4.2) .. (9,2.3) arc[radius=3mm, start angle=100, end angle=280] -- (17.1,3.7) arc[radius=3mm, start angle=280, end angle=360] -- cycle;
\draw[font=\Large] (12.5,2.2) node[maroon] {$B = \tilde{D}$};

\draw[very thick, blue] (4.6,1.9) arc[radius=4mm, start angle=180, end angle=360] -- (5.4,4.1) arc[radius=4mm, start angle=0, end angle=180] -- cycle;
\draw[font=\Large] (3.7,3) node[blue] {$C = \tilde{C_1}$};

\draw[very thick, cyan] (dd) circle(4mm);
\draw[font=\Large] (13,6.8) node[cyan] {$\tilde{C_2}$};

\draw[very thick, green] (8.6,1.9) arc[radius=4mm, start angle=180, end angle=360] -- (9.4,4.1) arc[radius=4mm, start angle=0, end angle=180] -- cycle;
\draw[font=\Large] (8.3,3.3) node[green] {$D$};

\draw[very thick, purple] (c) circle(5.7mm);
\draw[font=\Large] (8,1.8) node[purple] {$\tilde{D_1}$};

\draw[very thick, dark_green] (16.6,3.9) arc[radius=4.2mm, start angle=180, end angle=360] -- (17.4,6.1) arc[radius=4.2mm, start angle=0, end angle=180] -- cycle;
\draw[font=\Large] (17.9,5) node[dark_green] {$\tilde{D_2}$};

\end{tikzpicture}}
        \caption{$[u]$ and $[v]$ are not singletons}
        \label{case4}
    \end{figure}
    
    Let $L''=[2]$ be a two-element chain.
    Define a function $\alpha''$ on $L''$ such that $\alpha''(1) = \alpha(\widetilde{C}_1),\ \alpha''(2) = \alpha(\widetilde{C}_2)$.
    We define $\beta'',\gamma'',\delta''$ similarly.
    Then $\alpha''(L'') = \alpha(\widetilde{C}) = \alpha'(C)$.
    Likewise, $\beta''(L'') = \beta'(D),\ \gamma''(L'') = \gamma'([v])$, and $\delta''(L'') = \delta'([u])$.
    Thus, Inequality~(\ref{eqn:fft}) is equivalent to the statement 
    \begin{equation}\label{eqn:fft3}
        \alpha''(L'')\beta''(L'') \leq \gamma''(L'')\delta''(L'').
    \end{equation}
    Using the defining properties of the four functions $\alpha,\beta,\gamma,\delta$ we have that
     \begin{align*}
        \alpha''(1)\beta''(1)=\alpha(\widetilde{C}_1)\beta(\widetilde{D}_1) &\leq \gamma(\widetilde{C}_1\vee\widetilde{D}_1 )\delta(\widetilde{C}_1\wedge\widetilde{D}_1)= \gamma''(1)\delta''(1),\\
        \alpha''(1)\beta''(2)=\alpha(\widetilde{C}_1)\beta(\widetilde{D}_2) &\leq\gamma(\widetilde{C}_1\vee\widetilde{D}_2 )\delta(\widetilde{C}_1\wedge\widetilde{D}_2)= \gamma''(2)\delta''(1),\\
        \alpha''(2)\beta''(1)=\alpha(\widetilde{C}_2)\beta(\widetilde{D}_1) &\leq \gamma(\widetilde{C}_2\vee\widetilde{D}_1 )\delta(\widetilde{C}_2\wedge\widetilde{D}_1)= \gamma''(2)\delta''(1),\\
        \alpha''(2)\beta''(2)=\alpha(\widetilde{C}_2)\beta(\widetilde{D}_2) &\leq \gamma(\widetilde{C}_2\vee\widetilde{D}_2 )\delta(\widetilde{C}_2\wedge\widetilde{D}_2)= \gamma''(2)\delta''(2).
    \end{align*}
    Therefore, Inequality~(\ref{eqn:fft3}) holds by Lemma~\ref{lem:AD2}.
\end{proof}

\begin{corollary}\label{cor:check}
    Let $L$ be a finite congruence-uniform lattice. A weight function $\wt$ is setwise log-supermodular if and only if for any $A,B\subseteq L$ such that $|A\vee B|=|A\wedge B|=1$, we have
    \[ \lambda(A)\lambda(B) \leq \lambda(A\vee B)\lambda(A\wedge B). \]
\end{corollary}
\begin{proof}
    Setting $\alpha = \beta = \gamma = \delta = \lambda$, Theorem~\ref{thm:main2} implies that for any $A, B \subseteq L$,
 \[\lambda(A)\lambda(B) \leq \lambda(A \join B)\lambda(A \meet B).\]
Therefore, we can conclude that the weight function $\lambda$ is setwise log-supermodular. 
\end{proof}

The proof below is a modification of that suggested for Holley's theorem using the Four Functions Theorem in \cite{AD}.

\begin{corollary}\label{cor:Holley}
    Let $L$ be a finite congruence-uniform lattice and let $\lambda_1,\lambda_2$ be weight functions on $L$ satisfying $\mathbb{E}_{\lambda_1}(1)=\mathbb{E}_{\lambda_2}(1)=1$, i.e., $\lambda_1$ and $\lambda_2$ are probability measures. 
    Assume that for any $A,B\subseteq L$ such that $|A\vee B|=|A\wedge B|=1$, we have
    \[ \lambda_1(A)\lambda_2(B) \leq \lambda_1(A\vee B)\lambda_2(A\wedge B). \]
    Then $\Ebb_{\lambda_1}(f)\geq \Ebb_{\lambda_2}(f)$ for any increasing function $f$.
\end{corollary}
\begin{proof}
    Let $f$ be an increasing function on $L$. Note that for all $A,B\subseteq L$ satisfying $|A\vee B|=1=|A\wedge B|$, letting $A\vee B=\{v\}$ we have 
    \begin{align*}
        \lambda_1(A)(f\cdot\lambda_2)(B)&=\lambda_1(A)\sum_{p\in B}f(p)\lambda_2(p)\\
        &\le \lambda_1(A)\sum_{p\in B}f(v)\lambda_2(p)\\
        &= f(v)\lambda_1(A)\lambda_2(B)\\
        &\le f(v)\lambda_1(A\vee B)\lambda_2(A\wedge B)\\
        &=(f\cdot\lambda_1)(A\vee B)\lambda_2(A\wedge B),
    \end{align*}
    where the first inequality follows from $f$ being increasing and the second follows from the hypothesis. Thus, we can apply Theorem~\ref{thm:main2} with $\alpha=\lambda_1$, $\beta=f\cdot\lambda_2$, $\gamma=f\cdot\lambda_1$, and $\delta=\lambda_2$ to conclude that \[\lambda_1(A)(f\cdot\lambda_2)(B)\le (f\cdot\lambda_1)(A\vee B)\lambda_2(A\wedge B)\] for all $A,B\subseteq L$. Taking $A=B=L$, we find that 
    \begin{align*}
        \mathbb{E}_{\lambda_2}(f)&=\mathbb{E}_{\lambda_1}(1)\mathbb{E}_{\lambda_2}(f)=\lambda_1(L)(f\cdot \lambda_2)(L)\\
        &\le (f\cdot\lambda_1)(L)\lambda_2(L)=\mathbb{E}_{\lambda_1}(f)\mathbb{E}_{\lambda_2}(1)=\mathbb{E}_{\lambda_1}(f);
    \end{align*} 
    that is $\mathbb{E}_{\lambda_2}(f)\le \mathbb{E}_{\lambda_1}(f)$, as desired.
\end{proof}

\section{Proofs of Theorems~\ref{thm:main3} and~\ref{thm:main4}}\label{sec:CD}

In this section we prove Theorems \ref{thm:main3} and \ref{thm:main4}. To do so, we establish Lemmas~\ref{lem:sublattice_closure}, \ref{lemma:decomp}, \ref{lem:notpseudo}, and~\ref{lem:sublattice_pesudo-polygons} below. Note that Lemmas~\ref{lem:sublattice_closure} and~\ref{lemma:decomp} only require the lattice $L$ to be semidistributive. Their proofs use the semidistributive law and pseudo-polygonality. The following result, Lemma~\ref{lem:notpseudo}, is used in the proof of Lemma~\ref{lem:sublattice_pesudo-polygons}, but it only requires $L$ to be a lattice. Finally, Lemma~\ref{lem:sublattice_pesudo-polygons} along with Theorems~\ref{thm:main3} and~\ref{thm:main4} require $L$ to have the stronger property of congruence-uniformity as their proofs depend on applications of Theorem~\ref{thm:main2}.

\begin{lemma} \label{lem:sublattice_closure}
Let $L$ be a finite semidistributive lattice. 
If $A, B \subseteq L$ are such that $|A \join B| = 1 = |A \meet B|$, $A'$ is the sublattice of $L$ induced by $A$, and $B'$ is the sublattice of $L$ induced by $B$, then $A \join B = A' \join B'$ and $A \meet B = A' \meet B'$.
That is, $|A' \join B'| = 1 = |A' \meet B'|$. 
\end{lemma}

\begin{proof}
Let $A \meet B = \{x\}$. 
Then for any $a_1, a_2 \in A$ and $b \in B$, we have $a_1 \meet b = a_2 \meet b = x$. Consequently, $(a_1 \meet a_2) \meet b = x$. Moreover, since $L$ is meet-semidistributive, $(a_1 \join a_2) \meet b = x$.
Thus, we see that $\Meet A \meet b = \Join A \meet b = \{x\}$ for any $b\in B$. Similarly, $\Meet B \meet a = \Join B \meet a = \{x\}$ for any $a \in A$. Hence, we have $A' \meet B' = \{x\}$.

Now let $A \join B = \{y\}$. Using join-semidistributivity of $L$ and a similar argument, we can conclude that $A' \join B' = \{y\}$.
\end{proof}

\begin{figure}
\centering
\scalebox{0.7}{\begin{tikzpicture}
\begin{scope}
    \coordinate (v1) at (-1,1);
    \coordinate (v2) at (1,1);
    \draw (0,0) -- ++($4*(v1)$) -- ++($4*(v2)$) -- ++($-4*(v1)$) -- cycle;

    \foreach \x in {(0,0), (-1,1), (-2,2), (-4,4), (1,1), (0,2), (-1,3), (-2,4), (-3,5), (1,3), (0,4), (-1,5), (-2,6), (3,3), (2,4), (1,5), (0,6), (-1,7), (4,4), (3,5), (2,6), (0,8)}
        \filldraw \x circle(2pt);

    \draw (-2,2) -- (-1,3);
    \draw (0,2) -- (3,5);
    \draw (-2,4) -- (0,6);
    \draw (0,4) -- (2,6);
    \draw (1,1) -- (-3,5);
    \draw (1,3) -- (-2,6);
    \draw (3,3) -- (2,4);
    \draw (1,5) -- (-1,7);

    \path (-4,4) -- ++(135:.9cm) node[blue] {$A$};
    \draw (3,4.1) node[orange] {$B$};
    \path (3,5) -- ++(45:.9cm) node[green] {$B'$};
    \path (-3,5) -- ++(135:.9cm) node[red] {$C$};
    \path (.5, 1.5) -- ++(45:.8cm) node[purple] {$D$};

    \draw[very thick, orange] (4,3.7) arc[radius=3mm, start angle=270, end angle=450] .. controls (2.5,4.5) .. (2.3,6) arc[radius=3mm, start angle=0, end angle=180] -- (1.7,4) arc[radius=3mm, start angle=180, end angle=270] -- cycle;

    \draw[very thick, blue] (-4,4) circle(4mm);

    \draw[very thick, red] (-3,5) circle(4mm);

    \draw[very thick, green] (2.7,2.7) arc[radius=4.24mm, start angle=225, end angle=315] -- (4.3,3.7) arc[radius=4.24mm, start angle=-45, end angle=45] -- (2.3,6.3) arc[radius=4.24mm, start angle=45, end angle=180] -- (1.58,4) arc[radius=4.24mm, start angle=180, end angle=225] -- cycle;

    \draw[very thick, purple] (.3,2.3) arc[radius=4.24mm, start angle=45, end angle=225] -- (.7,.7) arc[radius=4.24mm, start angle=225, end angle=405] -- cycle;
\end{scope}
\end{tikzpicture}}
\caption{Congruence-uniform lattice with complementary sets $A,B$}
\label{fig:grid}
\end{figure}
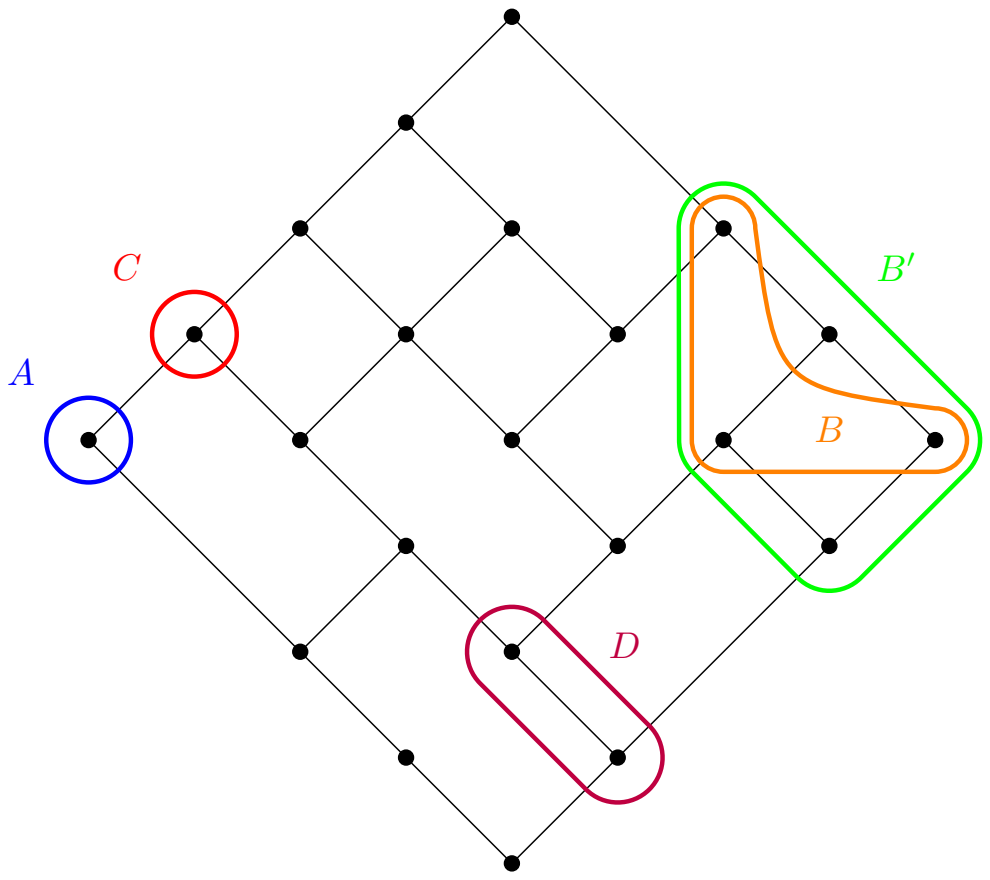

\begin{example}
    To illustrate Lemma~\ref{lem:sublattice_closure}, we consider the congruence-uniform lattice in Figure~\ref{fig:grid}. 
    Let $A$ be the single element circled on the left side of the figure and $B$ be the three elements inside the smaller orange curve on the right. 
    These sets satisfy $A\join B=\{\hat{1}\}$ and $A\meet B=\{\hat{0}\}$.

    The larger green circle on the right surrounds the elements of the sublattice~$B'$ generated by $B$.
    We observe that $A\join B'=\{\hat{1}\}$ and $A\meet B'=\{\hat{0}\}$, as stated in Lemma~\ref{lem:sublattice_closure}.
    
\end{example}

\begin{lemma}\label{lemma:decomp}
    Let $L$ be a finite semidistributive lattice and $P\subset L$ be a sublattice pseudo-polygon with $\min(P)=x$, $\max(P)=y$, and decomposition $\overline{P}=A\oplus B$. Assume $[x,y]$ is not a pseudo-polygon. Then there exists intervals $C,D\subset [x,y]$ for which
    \[A\vee D\subseteq C,\qquad A\wedge D=\{x\},\qquad B\wedge C\subseteq D,\qquad\text{and}\qquad B\vee C=\{y\}.\]
    Moreover, $x\notin D$ and $y\notin C$.
\end{lemma}
\begin{proof}
    Since $\min(A)\wedge\min(B)=x$ by assumption, it follows that there exists $s,t\in P$ such that 
    \begin{itemize}
        \item $x\lessdot s\le \min(A)$,
        \item $x\lessdot t\le \min(B)$,
        \item $s\not\le b$ for all $b\in B$, and
        \item $t\not\le a$ for all $a\in A$.
    \end{itemize}
    Let $u=s\vee t$. 
    Since $P$ is semidistributive, it follows that $I=[x,u]$ is a pseudo-polygon by Proposition~\ref{prop:semidist_pseudo_poly}. Since $[x,y]$ is not a pseudo-polygon, we have $u<y$.

    Next we claim that either $\max(A)\vee u < y$ or $\max(B)\vee u < y$. If this is not the case, then we have $\max(A)\vee u = y = \max(B)\vee u$, and thus by semidistributivity, $(\max(A)\wedge \max(B))\vee u = y$. However, $\max(A)\wedge \max(B)= x$ by assumption, thus giving the contradiction $u=y$.

    Without loss of generality, we may assume $\max(A)\vee u<y$. 
    The pseudo-polygon $I$ has decomposition $\overline{I}=I_1\oplus I_2$ with $s\in I_1$ and $t\in I_2$. Since $t=\min(I_2)\leq \min(B)$, $t\not\le a$ for all $a\in A$, and $A\wedge B=\{x\}$, it follows that $A\wedge I_2=\{x\}$. Define \[C=[\min(A)\vee\min(I_2),\max(A)\vee\max(I_2)].\] Since $\max(I_2)< u$ and $\max(A)\vee u<y$, it follows that $\max(I_2)\vee\max(A)<y$, i.e., $y\notin C$. In addition, since $A\vee B=\{y\}$ and $\min(A)\le c$ for all $c\in C$ by construction, we have that $B\vee C=\{y\}$. Next, define \[D=[\min(B)\wedge \min(C),\max(B)\wedge \max(C)].\] Note that $B\wedge C\subseteq D$. Since 
    \[ \min(D)=\min(B)\wedge \min(C),\qquad t\le \min(B),\qquad\text{and}\qquad t\le \min(C),\] it follows that $t\le \min(D)$, i.e., $x\notin D$. Moreover, since $d\le \max(B)$ for all $d\in D$ by construction and $A\wedge B=\{x\}$, it follows that $A\wedge D=\{x\}$.

    It remains to show that $A\vee D\subseteq C$. To see this, note that by definitions of $C$ and $D$, we have that $\max(C)\ge \max(A)$ and $\max(C)\ge \max(D)$. Consequently, $a\vee d\le \max(C)$ for all $a\in A$ and $d\in D$. Now, since $t\le\min(D)$, as noted above, we have that $t\le d$ for all $d\in D$. Thus, since $t\vee a\in C$ and $t\vee a\le d\vee a$ for all $a\in A$ and $d\in D$, we have that $a\vee d\ge \min(C)$ for all $a\in A$ and $d\in D$; thus, all together we have shown that $\min(C)\le a\vee d\le \max(C)$ for all $a\in A$ and $d\in D$, that is, $A\vee D\subseteq C$.
\end{proof}

\begin{example}
    Continuing the example in Figure~\ref{fig:grid}, there is a sublattice pseudo-polygon $P = \{\hat{0},\hat{1}\}\cup A\cup B'$. The indicated sets $C,D$ satisfy the properties given in Lemma~\ref{lemma:decomp}.
\end{example}

\begin{lemma}\label{lem:notpseudo}
    Let $L$ be a lattice and $A,B\subseteq L$ satisfy $|A\vee B|=|A\wedge B|=1$. If $A\vee B\subseteq A$ (resp., $A\wedge B\subseteq A$), then $|A|=|B|=1$ and $A\wedge B=B$ (resp., $A\vee B=B$).
\end{lemma}

\begin{proof}
    As the proofs are similar, we consider only the case of $A\vee B\subseteq A$. So, assume that $A\vee B=\{a^*\}\subseteq A$. Then for all $b\in B$, we have $b\le a^*$. Consequently, $B\subseteq A\wedge B$. As $|A\wedge B|=1$, it follows that $|B|=1$ and there exists $b^*\in B$ such that $A\wedge B=\{b^*\}=B$. But this implies that for all $a\in A$ we have $a\ge b^*$ so that $A\subseteq A\vee B\subseteq A$, i.e., $|A|=|\{a^*\}|=1$.
\end{proof}

\begin{lemma}\label{lem:sublattice_pesudo-polygons}
    Let $L$ be a finite congruence-uniform lattice and let $\lambda_1,\lambda_2$ be positive weight functions on $L$. Assume that 
    \begin{enumerate}
        \item[$(1)$] for every cover $x\lessdot y$ of $L$, we have $\lambda_1(x)\lambda_2(y)\le \lambda_1(y)\lambda_2(x)$; and
        \item[$(2)$] for every interval pseudo-polygon $P=[u,v]$ of $L$, if $\overline{P}=I_1\oplus I_2$, then $\lambda_1(I_1)\lambda_2(I_2)\le \lambda_1(v)\lambda_2(u)$.
    \end{enumerate}
    Then, for any $A,B\subseteq L$ satisfying $|A\wedge B|=|A\vee B|=1$, we have \[\lambda_1(A)\lambda_2(B)\le \lambda_1(A\vee B)\lambda_2(A\wedge B).\]
\end{lemma}

Before proving Lemma~\ref{lem:sublattice_pesudo-polygons}, we consider two quick examples to illustrate the necessity of both hypotheses in Lemma~\ref{lem:sublattice_pesudo-polygons}.

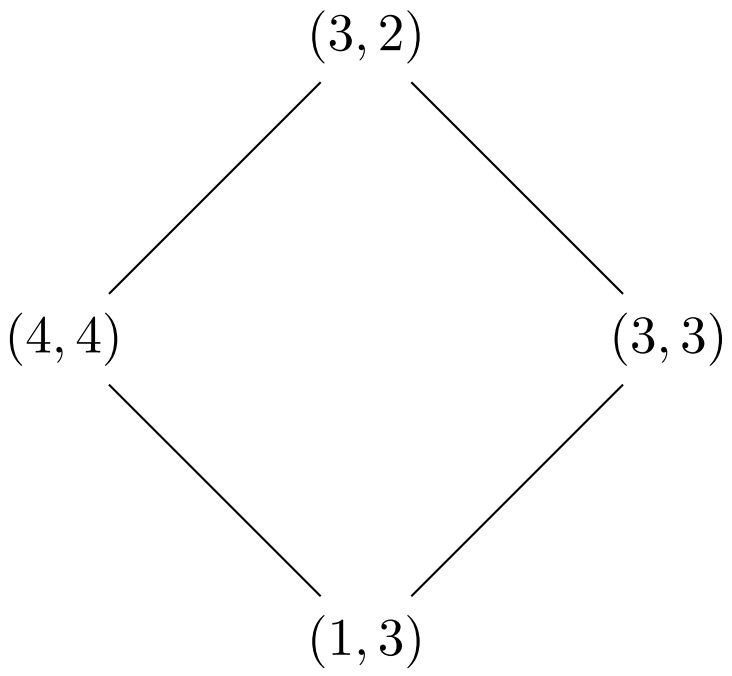
\begin{figure}
\begin{center}
\begin{tikzpicture}
    \node (n1) at (0,0) {$(1,3)$};
    \node (n2) at (-2,2) {$(4,4)$};
    \node (n3) at (2,2) {$(3,3)$};
    \node (n4) at (0,4) {$(3,2)$};
    \draw (n1) -- (n2) -- (n4) -- (n3) -- (n1);
\end{tikzpicture}
\caption{\label{fig:polygon_condition}A square poset labeled by a pair of functions $(\lambda_1,\lambda_2)$ that fails the conclusion of Lemma~\ref{lem:sublattice_pesudo-polygons}}
\end{center}
\end{figure}

\begin{example}
    Suppose $L_1 = [2]$ is a $2$-element chain. Then $L_1$ does not contain any interval pseudo-polygons, so assumption $(2)$ is automatic. On the other hand, taking $A=\{1\},\ B=\{2\}$, the conclusion of Lemma~\ref{lem:sublattice_pesudo-polygons} gives the inequality $\lambda_1(1)\lambda_2(2) \leq \lambda_1(2)\lambda_2(1)$, which is not true for all pairs of positive weight functions $\lambda_1,\lambda_2$. Hence, assumption $(1)$ is necessary.

    Now consider $L_2 = [2]\times[2]$, and define a pair of weight functions $\lambda_1,\lambda_2$ as in Figure~\ref{fig:polygon_condition}. Each of the four covers satisfies assumption $(1)$. However, if $x$ and $y$ denote the two distinct elements of $\overline{L}_2$, then $\lambda_1(x)\lambda_2(y)=12$ but $\lambda_1(x\vee y)\lambda_2(x\wedge y)=9$. This shows the necessity of assumption $(2)$.
\end{example}

\begin{proof}[Proof of Lemma~\ref{lem:sublattice_pesudo-polygons}]
    We proceed by induction on $|L|$. For our base case, we see that if $|L|=1,2$, then $L$ is a chain and the result follows as a consequence of assumption~$(1)$. So assume that $|L|\ge 3$ and the result holds for all congruence-uniform lattices with fewer elements than $L$. 
    
    Take $A,B\subseteq L$ satisfying $|A\wedge B|=|A\vee B|=1$ with $A\wedge B=\{x\}$ and $A\vee B=\{y\}$. If $I=[x,y]$ is an interval pseudo-polygon, then there exist $I_1$ and~$I_2$ for which $\overline{I}=I_1\oplus I_2$ with $A\subseteq I_1$ and $B\subseteq I_2$. Moreover, by assumption~$(2)$, we have \[\lambda_1(A)\lambda_2(B)\le \lambda_1(I_1)\lambda_2(I_2)\le  \lambda_1(v)\lambda_2(u)\] where the first inequality follows from $A\subseteq I_1$ and $B\subseteq I_2$. Thus, assume that~$I$ is not an interval pseudo-polygon. 

    In the case that either $A\wedge B$ or $A\vee B$ is contained in either $A$ or $B$, applying Lemma~\ref{lem:notpseudo}, we have that either $A=\{x\}$ and $B=\{y\}$ or $A=\{y\}$ and $B=\{x\}$. If $A=\{y\}$ and $B=\{x\}$, then we immediately have that \[\lambda_1(A)\lambda_2(B)=\lambda_1(y)\lambda_2(x)=\lambda_1(y)\lambda_2(x)=\lambda_1(A\vee B)\lambda_2(A\wedge B).\] Otherwise, as $x\le y$, there exists a sequence of elements $x=x_0\lessdot\cdots\lessdot x_n=y$. By assumption $(1)$, for $0\le i<n$, we have that \[\frac{\lambda_1(x_i)}{\lambda_2(x_i)}\le \frac{\lambda_1(x_{i+1})}{\lambda_2(x_{i+1})}.\] Consequently, we have that \[\frac{\lambda_1(x)}{\lambda_2(x)}=\frac{\lambda_1(x_0)}{\lambda_2(x_0)}\le \frac{\lambda_1(x_n)}{\lambda_2(x_n)}=\frac{\lambda_1(y)}{\lambda_2(y)},\] i.e., \[\lambda_1(A)\lambda_2(B)=\lambda_1(x)\lambda_2(y)\le \lambda_1(y)\lambda_2(x)=\lambda_1(A\vee B)\lambda_2(A\wedge B),\] as desired.

    Now, assume that neither $A\wedge B$ nor $A\vee B$ is contained in either $A$ or $B$. Let $\widehat{A}$ and $\widehat{B}$ denote the sublattices of $L$ induced by $A$ and $B$, respectively. Note that by Lemma~\ref{lem:sublattice_closure}, we have $\widehat{A}\wedge \widehat{B}=\{x\}$ and $\widehat{A}\vee \widehat{B}=\{y\}$. Applying Lemma~\ref{lemma:decomp} to the sublattice pseudo-polygon $P\subseteq I$ with $\overline{P}=\widehat{A}\oplus\widehat{B}$, there exist intervals $C,D\subseteq I$ for which 
    \[A\vee D\subseteq C,\qquad B\wedge C\subseteq D,\qquad A\wedge D=\{x\},\qquad B\vee C=\{y\},\] \[y\notin C,\qquad\text{and}\qquad x\notin D.\]
    Note that 
    \[A,D\subseteq [x,\max(C)]=I_1\qquad\text{and}\qquad B,C\subseteq [\min(D),y]=I_2\] with $|I_1|,|I_2|<|I|\le |L|$. Since every interval of $I_1$ (resp., $I_2$) is an interval of~$L$, applying our inductive hypothesis to $I_1$ (resp., $I_2$), it follows that for every $S,T\subseteq I_1$ (resp., $S,T\subseteq I_2$) satisfying $|S\wedge T|=|S\vee T|=1$, we have \[\lambda_1(S)\lambda_2(T)\le  \lambda_1(S\vee T)\lambda_2(S\wedge T).\] Consequently, we can apply Theorem~\ref{thm:main2} with $\alpha=\lambda_1$, $\beta=\lambda_2$, $\gamma=\lambda_1$ and $\delta=\lambda_2$ to conclude that
    \begin{equation}\label{eq:h1}
        \lambda_1(A)\lambda_2(D)\le \lambda_1(A\vee D)\lambda_2(x)\le \lambda_1(C)\lambda_2(x)
    \end{equation}
    and
    \begin{equation}\label{eq:h2}
        \lambda_1(C)\lambda_2(B)\le \lambda_1(y)\lambda_2(C\wedge B)\le \lambda_1(y)\lambda_2(D)
    \end{equation}
    where we have used that $A\vee D\subseteq C$ and $B\wedge C\subseteq D$. Multiplying $(\ref{eq:h1})$ and $(\ref{eq:h2})$ we obtain \[\lambda_1(A)\lambda_2(D)\lambda_1(C)\lambda_2(B)\le \lambda_1(C)\lambda_2(x)\lambda_1(y)\lambda_2(D)\] from which it follows that \[\lambda_1(A)\lambda_2(B)\le \lambda_1(y)\lambda_2(x)=\lambda_1(A\vee B)\lambda_2(A\wedge B),\] as desired.
\end{proof}

Using the lemmas above, we first establish Theorem~\ref{thm:main3}.

\begin{proof}[Proof of Theorem~\ref{thm:main3}]
If a weight function $\wt$ is setwise log-supermodular, then it is immediate that $\lambda(I_1)\lambda(I_2) \leq \lambda(v)\lambda(u)$ for any interval pseudo-polygon $P=[u,v]$ in $L$ with decomposition $\overline{P} = I_1\oplus I_2$.

Conversely, assume that $\lambda(I_1)\lambda(I_2) \leq \lambda(v)\lambda(u)$ for any interval pseudo-polygon $P=[u,v]$ in $L$ with decomposition $\overline{P} = I_1\oplus I_2$.
Let $A, B \subseteq L$ such that $|A \join B| = 1 = |A \meet B|$. Note that taking $\lambda_1=\lambda_2=\lambda$ in Lemma~\ref{lem:sublattice_pesudo-polygons}, assumption $(1)$ is satisfied immediately. Thus, we can apply Lemma~\ref{lem:sublattice_pesudo-polygons} to find that $\lambda(A)\lambda(B) \leq \lambda(A\vee B)\lambda(A\wedge B)$.

Thus, applying Corollary~\ref{cor:check}, the result follows. 
\end{proof}

Now we move to the proof of Theorem~\ref{thm:main4}.

\begin{proof}[Proof of Theorem~\ref{thm:main4}]
    Applying Lemma~\ref{lem:sublattice_pesudo-polygons}, it follows that for all $A,B\subset L$ satisfying $|A\wedge B|=|A\vee B|=1$, we have 
    \begin{equation}\label{eq:Holley}
        \lambda_1(A)\lambda_2(B)\le \lambda_1(A\vee B)\lambda_2(A\wedge B).
    \end{equation}
    Thus, applying Corollary~\ref{cor:Holley}, the result follows.
\end{proof}

\begin{example}
    Consider the weight function $\lambda$ on the pentagon lattice $L$ in Example~\ref{ex:pentagon} illustrated again below in Figure~\ref{fig:CD} (left).
    The only pseudo-polygon interval of $L$ is $L$ itself. By Theorem~\ref{thm:main3}, that $\lambda$ is setwise log-supermodular follows from the single inequality:
    \[ \lambda(\{x_2,x_3\})\lambda(\{x_4\}) = 3\cdot 4 \leq 2\cdot 6 = \lambda(x_5)\lambda(x_1). \]

    \begin{figure}[H]
        \centering
        $$\begin{tikzpicture}
\begin{scope}
    \node[draw,circle] (n1) at (0,0) {$6$};
    \node[draw,circle] (n2) at (-2,1) {$2$};
    \node[draw,circle] (n3) at (-2,2.5) {$1$};
    \node[draw,circle] (n4) at (0,3.5) {$2$};
    \node[draw,circle] (n5) at (2,1.75) {$4$};
    \draw (n1) -- (n2) -- (n3) -- (n4) -- (n5) -- (n1);    
\end{scope}
\begin{scope}[xshift=6cm]
    \node (n1) at (0,0) {$(0,3)$};
    \node (n2) at (-2,1) {$(2,1)$};
    \node (n3) at (-2,2.5) {$(1,2)$};
    \node (n4) at (0,3.5) {$(2,0)$};
    \node (n5) at (2,1.75) {$(2,2)$};
    \draw (n1) -- (n2) -- (n3) -- (n4) -- (n5) -- (n1);    
\end{scope}
\end{tikzpicture}$$
        \caption{(left) Pentagon lattice labeled by a weight function;\\
(right) Pentagon lattice labeled by a pair of functions $(\tilde{\lambda}_1,\tilde{\lambda}_2)$}
        \label{fig:CD}
    \end{figure}
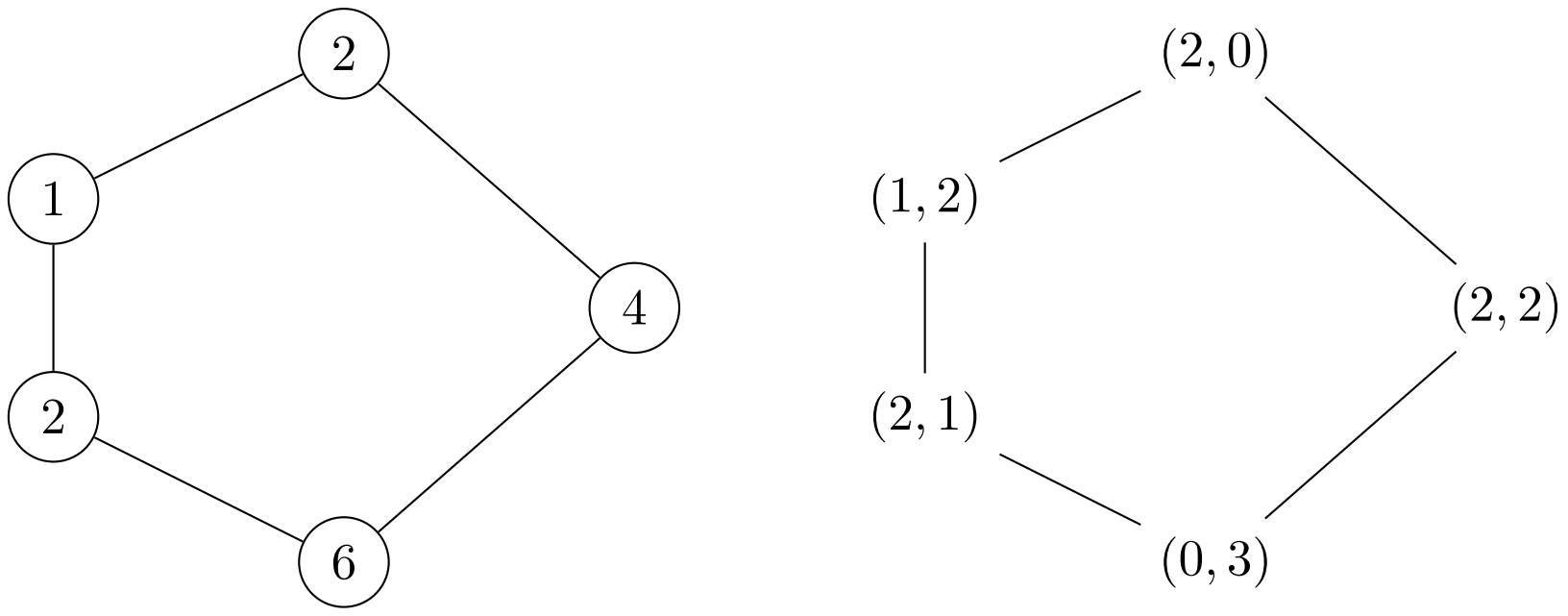
    
    Now consider the two functions $\tilde{\lambda}_1,\tilde{\lambda}_2$ defined on the right side of Figure~\ref{fig:CD}. These functions have total weights $\Ebb_{\tilde{\lambda}_1}(1)=7$ and $\Ebb_{\tilde{\lambda}_2}(1)=8$. Define their rescaled versions $\lambda_1 = \frac{1}{7}\tilde{\lambda}_1$ and $\lambda_2 = \frac{1}{8}\tilde{\lambda}_2$. To check the remaining conditions of Theorem~\ref{thm:main4}, we again observe that the only pseudo-polygon interval is $L$ itself, so there are two inequalities:
    \[ \lambda_1(\{x_2,x_3\})\lambda_2(\{x_4\}) = \frac{3}{7}\cdot\frac{2}{8} \leq \frac{2}{7}\cdot\frac{3}{8} = \lambda_1(x_5)\lambda_2(x_1) \]
    and
    \[ \lambda_1(\{x_4\})\lambda_2(\{x_2,x_3\}) = \frac{2}{7}\cdot\frac{3}{8} \leq \frac{2}{7}\cdot\frac{3}{8} = \lambda_1(x_5)\lambda_2(x_1). \]
    Hence, any increasing function $f$ satisfies $\Ebb_{\lambda_1}(f)\geq\Ebb_{\lambda_2}(f)$.

    As a final observation, we note that some rescaling is necessary since $\mathbbm{1}_L$ is an increasing function, but $\Ebb_{\tilde{\lambda}_1}(\mathbbm{1}_L) = 7 < 8 = \Ebb_{\tilde{\lambda}_2}(\mathbbm{1}_L)$.
\end{example}

\begin{example}
    Consider the weight function on the Tamari lattice in Figure~\ref{fig:tamari_weighted}. This lattice has nine interval polygons: six pentagons and three squares. One can verify that the inequalities for Theorem~\ref{thm:main3} hold on each of the interval polygons for this lattice, so we may conclude that $\lambda$ is setwise log-supermodular.
    
    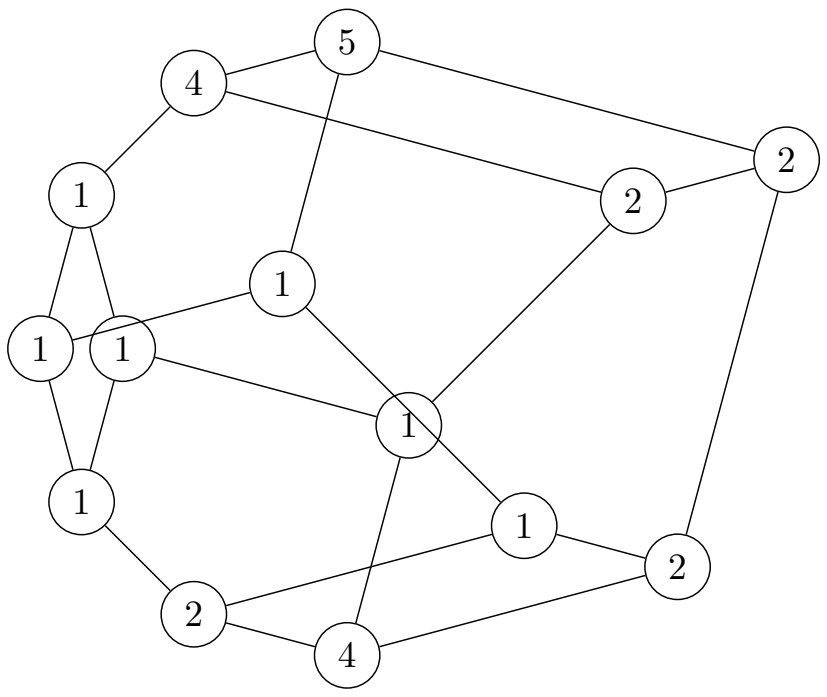
\begin{figure}[H]
\centering
\scalebox{0.7}{\begin{tikzpicture}
\begin{scope}
    \coordinate (v1) at (165:1.5);
    \coordinate (v2) at (135:1.5);
    \coordinate (v3) at (105:1.5);
    \coordinate (v4) at (75:1.5);
    \coordinate (v5) at (45:1.5);
    \coordinate (v6) at (15:1.5);

    \coordinate (p0) at (0,0);
    \coordinate (p1) at (v1);
    \coordinate (p2) at ($(v1)+(v2)$);
    \coordinate (p3) at ($(v1)+(v2)+(v3)$);
    \coordinate (p4) at ($(p3)+(v4)$);
    \coordinate (p5) at ($(p4)+(v5)$);
    \coordinate (p6) at ($(p5)+(v6)$);    
    \coordinate (p7) at ($(v1)+(v2)+(v4)$);
    
    \path[name path=q1] (0,0) -- ($2*(v4)$);
    \path[name path=q2] (p7) -- ++($-2*(v1)$);
    \path[name intersections={of=q1 and q2, by={p8}}] (0,0) -- (p8) -- (p7);
    
    \path[name path=q3] (p3) -- ++($2*(v6)$);
    \path[name path=q4] (p6) -- ++($-2*(v4)$);
    \path[name intersections={of=q3 and q4, by={p9}}] (p3) -- (p9) -- (p6);
    
    \path[name path=q5] (p5) -- ++($-3*(v1)$);
    \path[name path=q6] (p8) -- ++($2*(v5)$);
    \path[name intersections={of=q5 and q6, by={p10}}] (p5) -- (p10) -- (p8);

    \coordinate (p11) at ($(p10)+(v6)$);

    \path[name path=q7] (0,0) -- ++($4*(v6)$);
    \path[name path=q8] (p11) -- ++($-3*(v4)$);
    \path[name intersections={of=q7 and q8, by={p12}}] (p0) -- (p12) -- (p11);

    \coordinate (p13) at ($(p12)+(v1)$);

    \node[circle,draw] (n0) at (p0) {$4$};
    \node[circle,draw] (n1) at (p1) {$2$};
    \node[circle,draw] (n2) at (p2) {$1$};
    \node[circle,draw] (n3) at (p3) {$1$};
    \node[circle,draw] (n4) at (p4) {$1$};
    \node[circle,draw] (n5) at (p5) {$4$};
    \node[circle,draw] (n6) at (p6) {$5$};
    \node[circle,draw] (n7) at (p7) {$1$};
    \node[circle,draw] (n8) at (p8) {$1$};
    \node[circle,draw] (n9) at (p9) {$1$};
    \node[circle,draw] (n10) at (p10) {$2$};
    \node[circle,draw] (n11) at (p11) {$2$};
    \node[circle,draw] (n12) at (p12) {$2$};
    \node[circle,draw] (n13) at (p13) {$1$};

    \draw (n0) -- (n1) -- (n2) -- (n3) -- (n4) -- (n5) -- (n6);
    \draw (n2) -- (n7) -- (n4);
    \draw (n10) -- (n11) -- (n6);
    \draw (n12) -- (n13) -- (n1);
    \draw (n13) -- (n9);
    \draw (n0) -- (n8) -- (n7);
    \draw (n3) -- (n9) -- (n6);
    \draw (n5) -- (n10) -- (n8);
    \draw (n0) -- (n12) -- (n11);
\end{scope}
\end{tikzpicture}}
\caption{Weights on the Tamari lattice}
\label{fig:tamari_weighted}
\end{figure}
\end{example}

\subsubsection*{Acknowledgements}
The authors thank Nathan Reading and Bruce Sagan for helpful conversations.

\subsubsection*{AI Disclosure}
AI tools were used to assist with creating some of the figures. AI was not used for any other aspect of this project, including exploration, brainstorming, computation, mathematical reasoning, proving, writing, or proofreading.

\begin{itemize}
    \item About figures:
	\begin{itemize}
        \item Figures 1, 3, 4, 9, 10, 11, 12 were created using Tikz without the use of AI.
        \item Figures 2, 5, 6, 7, 8 were created using Tikz with some help of AI tools such as Claude Sonnet 5.5, Gemini 3.5 Flash, and Gemini 4 Hydrogen. 
	\end{itemize}
\end{itemize}

\bibliographystyle{plain}
\bibliography{bib_correlation}

\end{document}